\documentclass[11pt]{amsart}
\usepackage{ amssymb}
\usepackage{amsfonts}
\usepackage{mathrsfs}
\usepackage{graphicx}
\usepackage{booktabs}
\usepackage{array}
\usepackage{amsmath}\allowdisplaybreaks[4]
\usepackage[utf8]{inputenc}
\usepackage[numbers,sort&compress]{natbib}

\newtheorem{thm}{Theorem}[section]
\newtheorem{cor}[thm]{Corollary}
\newtheorem{lem}[thm]{Lemma}
\newtheorem{prop}[thm]{Proposition}
\theoremstyle{definition}

\theoremstyle{remark}
\newtheorem{rem}[thm]{Remark}

\numberwithin{equation}{section}

\begin{document}

\title[Weighted Maximal Regularity for the GNS System]
{Weighted Lorentz-Besov Maximal Regularity for the Fractional Generalized Navier--Stokes System}

\author[Qinghua Zhang, Shiwei Cao]{Qinghua Zhang$^{*,1,2}$, Shiwei Cao$^{1}$ }

\thanks{2020 Mathematics Subject Classification: Primary 35Q30; Secondary 35K55, 47D06.}

\thanks{{\it Addresses of the authors:} $^{1}$ School of Mathematics and Statistics, Nantong University, 9 Seyuan Road, Nantong 226019, Jiangsu, P. R. China; $^{2}$ Kezhou Campus, Xinjiang Tianshan University of Vocational and Technical, Artux 845350, Xinjiang Uygur Autonomous Region, P. R. China.}
\thanks{{\it * Corresponding author} E-mail: zhangqh@ntu.edu.cn}

\keywords{Fractional generalized Navier--Stokes system, Besov spaces with power-type weights, maximal regularity, strong solvability, regularity criterion for Leray--Hopf weak solutions}

\begin{abstract}
 This paper studies the fractional-dissipative generalized Navier--Stokes system under power-type weighted Besov assumptions. We rely on the theory of homogeneous Besov and Sobolev spaces with $|x|^\beta$ weights developed in a companion work. We first establish $C_0$-continuity and weighted Lorentz--Besov maximal regularity for the semigroup $e^{-\mu t(-\Delta)^\alpha}$ generated by the fractional Laplacian on $\mathbb R^N$. Using these semigroup estimates and fixed-point arguments in critical weighted Besov spaces, we prove global well-posedness for small solenoidal initial data. Furthermore, we obtain a new regularity condition: any Leray--Hopf weak solution satisfying $u\in L^\infty(0,\infty;L^2_\beta)$ with $\beta\le 2\alpha-1-N/2$ becomes a strong solution.
\end{abstract}
\maketitle
\section{Introduction}

This paper is devoted to the fractional-dissipative generalized Navier--Stokes (GNS) system
\begin{equation}\label{eqn:gns}
\left\{\begin{array}{l}
\partial_{t}u+\mu(-\Delta)^{\alpha}u+u\cdot\nabla u+\nabla \pi=0,\;\;t>0,\;x\in\mathbb{R}^{N},\\
\operatorname{div}u=0,\;\;t>0,\;x\in\mathbb{R}^{N},\\
\;u(0,x)=u_{0}(x),\;\;x\in\mathbb{R}^{N},
\end{array} \right.
\end{equation}
where $\mu>0$ and $1/2<\alpha<(N+2)/4$.
Here $u$ denotes the velocity field and $\pi$ stands for the pressure, while $u_0$ is the initial solenoidal velocity.
When $\alpha=1$, this system reduces to the classical incompressible Navier--Stokes equations.

The well-posedness and regularity theory for this fractional model has been extensively studied in unweighted settings.
The foundational theory of Leray--Hopf weak solutions for the classical Navier--Stokes system dates back to Hopf \cite{ho1951}, Ladyzhenskaya, Lions and Serrin; for the fractional-diffusion case, Lions \cite{li1969} first established global regularity for $N=3$ when $\alpha\ge (N+2)/4$, and Wu \cite{wu2003} later extended this result to general spatial dimensions.
For the range $1/2<\alpha<(N+2)/4$, global regularity for large-data weak solutions remains open.
A large body of literature is concerned with small-data global well-posedness and regularity criteria in various critical function spaces; representative contributions include Wu \cite{wu2005}, Li and Zhai \cite{lz2010}, Yu and Zhai \cite{yz2012}, Chen \cite{ch2017}, and Duan \cite{du2018}.

Maximal regularity theory serves as a powerful tool for the analysis of such evolution equations.
Lebesgue-type maximal regularity for the Stokes semigroup was established by Giga and Sohr \cite{gs1991}, and subsequently improved by Ri, Zhang and Zhang \cite{rzz2016}, Pr\"uss and Wilke \cite{pw2018}.
Kozono and Shimizu \cite{ks2019} further extended maximal regularity estimates for the heat semigroup from Lebesgue spaces to Lorentz--Besov spaces.
More recently, Cao, Zhang and Zhang \cite{zcz2024} developed Lorentz--Besov maximal regularity for the fractional semigroup $e^{-\mu t(-\Delta)^\alpha}$ and applied it to generalized fluid systems.
Nevertheless, nearly all of these maximal-regularity results are formulated in unweighted spaces.

The extension to power-weighted settings encounters substantial technical obstacles, mainly stemming from low-frequency difficulties within homogeneous weighted Littlewood--Paley analysis.
These functional-analytic obstacles are resolved in the companion paper, where the authors develop the full theory of homogeneous Besov and Sobolev spaces with power-type weights $|x|^\beta$, including weighted Bernstein inequalities, embeddings, interpolation, and paraproduct estimates.

In the present work, we build upon this weighted function-space framework and pursue two main objectives.
First, we investigate the generalized heat semigroup $e^{-\mu t(-\Delta)^{\alpha}}$.
We establish its $C_0$-continuity and analyticity on weighted $L^p_\beta$ spaces, and derive weighted Lorentz--Besov maximal regularity estimates.
The $C_0$-continuity, which follows from multiplier continuity in weighted $L^p$ spaces, is explicitly verified here for the weighted setting.

Second, we apply these semigroup estimates to the fractional generalized Navier--Stokes system.
Using a contraction-mapping argument in critical weighted homogeneous Besov spaces, we prove global well-posedness for small solenoidal initial data.
As a direct consequence, for $p\ge N/(2\alpha-1)$, initial data $u_0\in L^{p}_{2\alpha-1-N/p}$ with sufficiently small norm yield global strong solutions.
This outcome contrasts with the classical Navier--Stokes case $\alpha=1$, where only local strong solutions are generally available for $L^p$ initial data with $p>N$.
Moreover, we derive a new regularity criterion: any Leray--Hopf weak solution satisfying $u\in L^\infty(0,\infty;L^2_{\beta})$ for some $\beta\le 2\alpha-1-N/2$ must be a strong solution.

The scaling invariance of the GNS system guides the selection of our critical weighted Besov spaces.
The nonlinear convective term is controlled via Bony paraproduct calculus, whose weighted versions are available from the companion theory.
The regularity criterion combines energy identities and weighted norm bounds to upgrade weak solutions to strong solutions under the proposed power-weighted condition.

The paper is organised as follows.
Section \ref{sec:prelim} collects notation and recalls the necessary definitions and theorems from the companion weighted Besov and Sobolev space theory.
Section \ref{sec:semigroup} establishes $C_0$-continuity, analyticity, and weighted Lorentz--Besov maximal regularity for the fractional semigroup $e^{-\mu t(-\Delta)^\alpha}$.
Section \ref{sec:wellposedness} addresses small-data global well-posedness of the GNS system in critical weighted Besov spaces.
stablishes a weighted condition ensuring that a Leray--Hopf weak solution becomes a strong solution.

\section{Preliminaries and Weighted Function Spaces}\label{sec:prelim}

Throughout this paper, let $C_{c}^{\infty}(\mathbb{R}^{N})$ denote the space of compactly supported smooth functions and $\mathcal{S}(\mathbb{R}^{N})$ the Schwartz space of rapidly decreasing functions. The Fourier transform on $\mathcal{S}(\mathbb{R}^{N})$ is $\widehat{f}(\xi)=(\mathcal{F}f)(\xi)=\int_{\mathbb{R}^{N}}e^{-i\xi\cdot x}f(x)\,dx$, with inverse transform $(\mathcal{F}^{-1}f)(x)=(2\pi)^{-N}\int_{\mathbb{R}^{N}}e^{i x\cdot\xi}f(\xi)\,d\xi$. We write $\mathcal{S}'(\mathbb{R}^{N})$ for the space of tempered distributions, the dual of $\mathcal{S}(\mathbb{R}^{N})$. For convenience, we omit the symbol $\mathbb{R}^{N}$ in the notation of function spaces when no confusion arises.

Some basic properties and auxiliary estimates for the weighted Besov and Lebesgue spaces used below are established in the companion paper submitted to \textit{Bulletin of the Belgian Mathematical Society -- Simon Stevin}.

Given $\beta\in\mathbb{R}$ and $1\leq p\leq\infty$, the weighted space $L^{p}_{\beta}$ consists of measurable functions $f$ satisfying $|\cdot|^{\beta}f\in L^{p}$, with norm $\|f\|_{L^{p}_{\beta}}=\||\cdot|^{\beta}f\|_{p}$. Here $L^{p}$ is the standard Lebesgue space, and $p'$ stands for its conjugate exponent satisfying $1/p+1/p'=1$. The space $L^{p}_{\beta}$ is a Banach space (see \cite{li1976}), and $L^{p'}_{-\beta}$ is its dual for $1\leq p<\infty$. The operator $T_{\beta}f=|x|^{\beta}f$ gives an isomorphism from $L^{p}_{\beta}$ onto $L^{p}$. Moreover, $\mathcal{S}\hookrightarrow L^{p}_{\beta}$ continuously if $\beta\geq0$, or $1<p\leq\infty$ and $-N/p<\beta<0$; conversely, $L^{p}_{\beta}\hookrightarrow\mathcal{S}'$ continuously if $\beta\leq0$, or $1<p\leq\infty$ and $0<\beta<N/p'$. For $1\leq p<\infty$, $C_{c}^{\infty}$ and $\mathcal{S}$ are both dense in $L_{\beta}^{p}$.

We next recall the Littlewood--Paley decomposition; for a thorough treatment, see \cite[\S 2.3]{bcd2011}. Choose $\varphi\in C_{c}^{\infty}$ with $0\leq\varphi\leq1$, $\mathrm{supp}\,\varphi\subseteq \mathcal{C}_{\varphi}:=\{\xi\in\mathbb{R}^{N}:3/4\leq|\xi|\leq8/3\}$, such that
\begin{equation*}
  \sum_{j\in\mathbb{Z}}\varphi(2^{-j}\xi)=1,\quad \forall\;\xi\in\mathbb{R}^{N}\setminus\{0\}.
\end{equation*}
For each $j\in\mathbb{Z}$ and $f\in \mathcal{S}'(\mathbb{R}^{N})$, define the dyadic blocks
\begin{align*}
\dot{\Delta}_{j}f=\varphi(2^{-j}D)f,\quad \dot{S}_{j}f=\chi(2^{-j}D)f,
\end{align*}
where $\varphi(2^{-j}D)f=\mathcal{F}^{-1}\big(\varphi(2^{-j}\xi)\mathcal{F}f\big)$ and similarly $\chi(2^{-j}D)f=\mathcal{F}^{-1}\big(\chi(2^{-j}\xi)\mathcal{F}f\big)$, with
\begin{align*}
\chi(\xi)=1-\sum_{j\geq0}\varphi(2^{-j}\xi),\quad \forall\;\xi\in\mathbb{R}^{N}.
\end{align*}
Set $h=\mathcal{F}^{-1}\varphi$ and $\tilde{h}=\mathcal{F}^{-1}\chi$. Then $\dot{\Delta}_{j}f=2^{jN}h(2^{j}\cdot)\ast f$ and $\dot{S}_{j}f=2^{jN}\tilde{h}(2^{j}\cdot)\ast f$.

Unless otherwise stated, we work under the following exponent condition:
 \begin{equation}\label{cd:pb}
  1<p<\infty,\quad -\frac{N}{p}<\beta<\frac{N}{p'}.
\end{equation}

Define
\begin{displaymath}
\mathcal{S}_{m}'=\big\{f\in\mathcal{S}': \exists\;1\leq q\leq\infty,\;-N<\gamma<N \text{ such that } \lim_{j\rightarrow-\infty}\||\cdot|^{\gamma}\dot{S}_{j}f\|_{q}=0\big\}.
\end{displaymath}

Given $s,\beta\in \mathbb{R}$ and $p,r\in[1,\infty]$, the homogeneous power-weighted Besov space is defined by
\begin{align*}
\dot{B}_{p,r}^{s,\beta}=\big\{f\in \mathcal{S}'_{m}:\|f\|_{\dot{B}_{p,r}^{s,\beta}}=\big\|\big(2^{js}\||\cdot|^{\beta}\dot{\Delta}_{j}f\|_{p}\big)_{j\in\mathbb{Z}}\big\|_{\ell^{r}}<\infty\big\},
\end{align*}
where $\|(a_{j})\|_{\ell^{r}}=\big(\sum_{j\in\mathbb{Z}}|a_{j}|^{r}\big)^{1/r}$ for $1\leq r<\infty$ and $\|(a_{j})\|_{\ell^{r}}=\sup_{j\in\mathbb{Z}}|a_{j}|$ for $r=\infty$.

We record several elementary embedding relations for these weighted spaces:
\begin{equation*}
\dot{B}^{0,\beta}_{p,1}\hookrightarrow L_{\beta}^{p}\hookrightarrow\dot{B}^{0,\beta}_{p,\infty}.
\end{equation*}
In addition, suppose that $p,q,\beta,\gamma$ satisfy
\begin{align}\label{cd:exp}
 1<p\leq q<\infty,\;\;-\frac{N}{q}<\gamma\leq\beta<\frac{N}{p'},
\end{align}
and $1\leq r_{1}\leq r_{2}\leq\infty$. Then we have
\begin{equation}\label{emb:bes}
  \dot{B}^{s,\beta}_{p,r_{1}}\hookrightarrow\dot{B}^{s-\delta,\gamma}_{q,r_{2}},\quad \dot{B}^{\delta,\beta}_{p,1}\hookrightarrow L^{\gamma}_{q},\quad L_{\beta}^{p}\hookrightarrow\dot{B}^{-\delta,\gamma}_{q,\infty}.
\end{equation}
The following embeddings also hold (as shown in the companion paper):
\begin{align}
\nonumber &\dot{B}_{p,p}^{0,\beta}\hookrightarrow L_{\beta}^{p}\;\;\textrm{for}\;\;1<p<2\;\;\textrm{and}\;\;N-\frac{2N}{p}<\beta<0,\;\;\textrm{and}\\
 \label{emb:bes1} &L_{\beta}^{p}\hookrightarrow\dot{B}_{p,p}^{0,\beta}\;\;\textrm{for}\;\;2<p<\infty\;\;\textrm{and}\;\;0<\beta<N-\frac{2N}{p}.
\end{align}

Assume that $s,p,r,\beta$ satisfy \eqref{cd:pb} and
\begin{align}\label{cd:spbr}
 s<\beta+\frac{N}{p},\;\; \text{or}\;\; s=\beta+\frac{N}{p}\text{ and } r=1.
\end{align}
Then $\dot{B}^{s,\beta}_{p,r}$ is complete under its norm and enjoys Fatou's property: for any bounded sequence $\{f_{k}\}$ in $\dot{B}^{s,\beta}_{p,r}$, there exists a subsequence $\{f_{k_{j}}\}$ and an element $f\in\dot{B}^{s,\beta}_{p,r}$ such that $f_{k_{j}}\to f$ in $\mathcal{S}'$, and
\begin{align*}
\|f\|_{\dot{B}^{s,\beta}_{p,r}}\leq C\liminf_{j\rightarrow\infty}\|f_{k_{j}}\|_{\dot{B}^{s,\beta}_{p,r}}.
\end{align*}
\begin{rem}\label{rem:uc}
Analogously to the unweighted case, we can prove that the weighted Besov space $\dot{B}_{p,r}^{s,\beta}$ is uniformly convex under conditions  \eqref{cd:pb} and \eqref{cd:spbr}.
\end{rem}

\begin{prop}\label{prop:uv1}
Let $s,p,\beta,r$ and $s_{i},p_{i},\beta_{i},r_{i}$ ($i=1,2$) be exponents with $1<p,p_{i}<\infty$, $1\leq r,r_{i}\leq\infty$, satisfying \eqref{cd:pb}, \eqref{cd:spbr}, $s=s_{1}+s_{2}$ and $1/p=1/p_{1}+1/p_{2}$.
If additionally $s>0$ and $1/p=1/r_{1}+1/r_{2}$, then
\begin{equation}\label{ine:uv1}
  \|fg\|_{\dot{B}^{s,\beta}_{p,r}}\leq C\|f\|_{L_{\beta_{1}}^{p_{1}}}\|g\|_{\dot{B}^{s,\beta_{2}}_{p_{2},r}}+C\|g\|_{L_{\beta_{1}}^{p_{1}}}\|f\|_{\dot{B}^{s,\beta_{2}}_{p_{2},r}}.
\end{equation}

Furthermore, suppose
\begin{align*}
s>0,\;\frac{1}{r}=\frac{1}{r_{1}}+\frac{1}{r_{2}},\;\; \text{or}\;\; s=0,\;r=\infty,\;\frac{1}{r_{1}}+\frac{1}{r_{2}}=1,
\end{align*}
and
\begin{align*}
s_{1}<0,\;\;\text{or}\;\; s_{1}=0,\;r_{1}=1,\;r_{2}=r,
\end{align*}
together with $-N/p_{1}<\beta_{1}<N/p_{1}'$. Then
\begin{equation}\label{ine:uv2}
  \|fg\|_{\dot{B}^{s,\beta}_{p,r}}\leq C\|f\|_{\dot{B}^{s_{1},\beta_{1}}_{p_{1},r_{1}}}\|g\|_{\dot{B}^{s_{2},\beta_{2}}_{p_{2},r_{2}}}+C\|g\|_{\dot{B}^{s_{1},\beta_{1}}_{p_{1},r_{1}}}\|f\|_{\dot{B}^{s_{2},\beta_{2}}_{p_{2},r_{2}}}.
\end{equation}
\end{prop}

\begin{rem}
For each $\lambda>0$, direct computation yields
\begin{equation*}
\|\dot{\Delta}_{j}(f(\lambda\cdot))\|_{L_{\beta}^{p}}=\lambda^{-\beta-N/p}\|\check{\varphi}_{2^{-j}\lambda}\ast f\|_{L_{\beta}^{p}},
\end{equation*}
where $\check{\varphi}_{2^{-j}\lambda}(\cdot)=2^{jN}\lambda^{-N}\check{\varphi}(2^{j}\lambda^{-1}\cdot)$. Consequently,
\begin{equation}\label{equ:ule}
\|f(\lambda\cdot)\|_{\dot{B}^{s,\beta}_{p,r}}=\lambda^{s-\beta-N/p}\big\|\big(2^{j}\lambda^{-1}\|\check{\varphi}_{2^{-j}\lambda}\ast f\|_{L_{\beta}^{p}}\big)_{j}\big\|_{\ell^{r}}\approx \lambda^{s-\beta-N/p}\|f\|_{\dot{B}^{s,\beta}_{p,r}},
\end{equation}
where $\approx$ stands for equivalence of norms. This scaling behaviour is analogous to the unweighted setting.
\end{rem}

Let $s,\beta\in \mathbb{R}$ and $p\in[1,\infty]$ satisfy \eqref{cd:pb}. Define the fractional operator $\Lambda^{s}=\mathcal{F}^{-1}|\xi|^{s}\mathcal{F}$ and the weighted homogeneous Sobolev space
\begin{equation*}
  \dot{H}_{p}^{s,\beta}=\big\{f\in \mathcal{S}_{m}':\Lambda^{s}f\in L^{p}_{\beta}\big\}.
\end{equation*}
Equipped with the norm $\|\Lambda^{s}f\|_{L^{p}_{\beta}}$, $\dot{H}_{p}^{s,\beta}$ is a normed space. Under condition \eqref{cd:spbr}, it becomes a Banach space. The following embeddings relate $\dot{H}_{p}^{s,\beta}$ and $\dot{B}_{p,r}^{s,\beta}$:
\begin{align*}
  \dot{B}_{p,1}^{s,\beta}\hookrightarrow\dot{H}_{p}^{s,\beta}\hookrightarrow \dot{B}_{p,\infty}^{s,\beta}.
\end{align*}
For real interpolation, we have
\begin{align}\label{int:bh}
(\dot{B}_{p,r_{0}}^{s_{0},\beta_{0}},\dot{B}_{p,r_{1}}^{s_{1},\beta_{1}})_{\varepsilon,r}=(\dot{H}_{p}^{s_{0},\beta_{0}},\dot{H}_{p}^{s_{1},\beta_{1}})_{\varepsilon,r}=\dot{B}_{p,r}^{s,\beta}.
\end{align}
Here $p\in(1,\infty)$, $r_{i},r\in[1,\infty]$, and $\beta_{i},\beta,s_{i}\in\mathbb{R}$ are such that each triple $(s_{i},p,\beta_{i},r_{i})$ satisfies \eqref{cd:pb} and \eqref{cd:spbr} for $i=0,1$, and
$\beta=(1-\varepsilon)\beta_{0}+\varepsilon\beta_{1}$, $s=(1-\varepsilon)s_{0}+\varepsilon s_{1}$
for some $\varepsilon\in(0,1)$. Further details can be found in the companion paper.

Suppose $p_{i}\in[1,\infty]$, $i=0,1$, and $1/p=(1-\varepsilon)/p_{0}+\varepsilon/p_{1}$. Then (see \cite{li1976}, \cite[\S 5.3--5.5]{bl1976})
\begin{align*}
(L^{p_{0}}_{\beta_{0}},L^{p_{1}}_{\beta_{1}})_{\varepsilon,q}=L^{p,q}_{\beta},
\end{align*}
where $L^{p,q}_{\beta}$ denotes the Lorentz space on $\mathbb{R}^{N}$ with measure $|x|^{\beta p}dx$. This coincides with $L^{p}_{\beta}$ when $q=p$.

The operator $\Lambda^{s}:\dot{H}_{p}^{s,\beta}\to L^{p}_{\beta}$ is an isomorphism with inverse $\Lambda^{-s}$. Using this interpolation result for $p_{0},p_{1}$, we obtain
\begin{align*}
\Lambda^{s}:(\dot{H}_{p_{0}}^{s,\beta},\dot{H}_{p_{1}}^{s,\beta})_{\varepsilon,p}\to (L^{p_{0}}_{\beta},L^{p_{1}}_{\beta})_{\varepsilon,p}=L^{p}_{\beta},
\end{align*}
which gives the interpolation identity
\begin{equation*}
  (\dot{H}_{p_{0}}^{s,\beta},\dot{H}_{p_{1}}^{s,\beta})_{\varepsilon,p}=\dot{H}_{p}^{s,\beta}.
\end{equation*}

We conclude this section with a brief review of abstract-valued function spaces. Let $X$ be a Banach space, $0<T\leq\infty$, $1<\rho<\infty$ and $1\leq q\leq\infty$. Denote by $L_{T}^{0}(X)$ the collection of strongly measurable $X$-valued functions on $[0,T)$, and set
\[
L_{T}^{\rho}(X)=\big\{f\in L_{T}^{0}(X):\|f\|_{L_{T}^{\rho}(X)}=\Big(\int_{0}^{T}\|f(t)\|_{X}^{\rho}dt\Big)^{1/\rho}<\infty\big\}.
\]
When $T=\infty$, we write simply $L^{0}(X)$ and $L^{\rho}(X)$.

We next introduce $X$-valued Lorentz spaces. These consist of $f\in L_{T}^{0}(X)$ with finite norm
\begin{align*}
\|f\|_{L_{T}^{\rho,q}(X)}:=\begin{cases}
\displaystyle\Big(\int_{0}^{\infty}\big(t^{-1/\rho}f^{**}(t)\big)^{q}\frac{dt}{t}\Big)^{1/q}<\infty,& q<\infty,\\[4pt]
\displaystyle\sup_{t>0}t^{-1/\rho}f^{**}(t),& q=\infty.
\end{cases}
\end{align*}
Here $f^{*}(s)=|\{t\in[0,T):\|f(t)\|_{X}>s\}|$ and $f^{**}(t)=\sup\{s>0:f^{*}(s)\leq t\}$. As in the scalar case, $L_{T}^{\rho,q}(X)$ is the real interpolation space $(L_{T}^{1}(X),L_{T}^{\infty}(X))_{1-1/\rho,q}$, with norm equivalence constant independent of $T$ and $X$. In particular, for $1<\rho<\infty$, $L_{T}^{\rho,\infty}(X)$ coincides with the weak $L^{\rho}$ space $L_{T,w}^{\rho}(X)$, characterised by $\sup_{s>0}s^{\rho}f^{*}(s)<\infty$.

Now let $X_{0},X_{1}$ be Banach spaces, $1<\rho_{1}\leq\rho\leq\rho_{2}<\infty$ with $1/\rho=(1-\lambda)/\rho_{1}+\lambda/\rho_{2}$ for some $\lambda\in(0,1)$, and $q_{1},q_{2},q\in [1,\infty]$. We have the interpolation identity
\begin{align}\label{rel:int}
(L_{T}^{\rho_{1},q_{1}}(X_{0}),L_{T}^{\rho_{2},q_{2}}(X_{1}))_{\lambda,q}=L_{T}^{\rho,q}\big((X_{0},X_{1})_{\lambda,q}\big),
\end{align}
where the embedding constant is independent of $T$, $X_{0}$ and $X_{1}$. For further background, see \cite[\S 5.3, 5.6, 5.8]{bl1976}, \cite[\S 1.18.6]{tr1978}, \cite{cw1974} and \cite[\S 7.25]{af2003}.

The following estimate follows by interpolation.
\begin{lem}\label{lem:pfg}
Let $1<\rho\leq\rho_{1},\rho_{2}<\infty$, $1\leq r,r_{1}\leq \infty$ and $1/\rho=1/\rho_{1}+1/\rho_{2}$. Then
\begin{equation*}
\|fg\|_{L^{\rho,r}(\mathbb{R})}\leq C\|f\|_{L^{\rho_{1},r_{1}}(\mathbb{R})}\|g\|_{L^{\rho_{2},r}(\mathbb{R})},
\end{equation*}
where $C>0$ is independent of $f$ and $g$.
\end{lem}

\section{Maximal Regularity of the Fractional Heat Semigroup in Power-Weighted Besov Spaces}\label{sec:semigroup}

Given $0<\alpha,\mu<\infty$, consider the fractional Laplacian $(-\Delta)^{\alpha}$ as an operator defined in $L^{p}_{\beta}$ and denote by $A_{\alpha}=\mu(-\Delta)^{\alpha}$. Its domain is $D(A_{\alpha})=\{f\in L^{p}_{\beta}:A_{\alpha}f\in L^{p}_{\beta}\}=L^{p}_{\beta}\cap \dot{H}_{p}^{2\alpha,\beta}$.
 \begin{lem}\label{lem:1.20}
 Suppose that $p,\beta$ satisfy the assumption \eqref{cd:pb}. Then $A_{\alpha}$ is a closed operator in $L^{p}_{\beta}$. Moreover, for all $\eta>0$, the sum $\eta I+A_{\alpha}$ is bijective. Its inverse $(\eta I+A_{\alpha})^{-1}$ belongs to $\mathcal{L}(L^{p}_{\beta})$ and satisfies
 \begin{equation}\label{est:ame}
  \|(\eta I+A_{\alpha})^{-1}\|_{\mathcal{L}(L^{p}_{\beta})}\leq \frac{C}{\eta},
 \end{equation}
 where the constant $C$ is independent of $\eta$.
\end{lem}
\begin{proof} Treat $(\eta I+A_{\alpha})^{-1}$ as a multiplier, which yields $(\eta I+A_{\alpha})^{-1}=\mathcal{F}^{-1}(\eta+\mu|\xi|^{2\alpha})^{-1}\mathcal{F}$. For any multi-index $b$, we have
\begin{equation*}
  |\partial_{\xi}^{b}(\eta+\mu|\xi|^{2\alpha})^{-1}|\leq \frac{C_{\alpha,b}}{|\xi|^{|b|}} \sum_{k=1}^{|b|} \frac{(\mu|\xi|^{2\alpha })^{k}}{(\eta+\mu|\xi|^{2\alpha})^{k+1}}\leq  \frac{|b|C_{\alpha,b}}{\eta|\xi|^{|b|}} ,\;\;\forall\;\xi\neq0.
\end{equation*}
By \cite[Theorem 3]{kw1979}, together with arguments in the companion paper, we deduce that $\eta I+A_{\alpha}$ is bijective, its inverse $(\eta I+A_{\alpha})^{-1}$ is bounded on $L^{p}_{\beta}$, and \eqref{est:ame} is satisfied. Consequently, $\eta I+A_{\alpha}$ is closed, and so is $A_{\alpha}$.
\end{proof}

\begin{rem}
We can further show that $A_{\alpha}$ is injective. Suppose $A_{\alpha}f=0$. Then $\dot{\Delta}_{j}(-\Delta)^{\alpha}f=0$ for all $j\in\mathbb{Z}$. Applying $(-\Delta)^{-\alpha}$ to both sides yields $\dot{\Delta}_{j}f=0$. It then follows that $f=\sum_{j\in \mathbb{Z}}\dot{\Delta}_{j}f=0$, which proves the injectivity of $A_{\alpha}$ on $L^{p}_{\beta}$.
\end{rem}

Define the generalized heat semigroup $\{e^{-tA_{\alpha}}\}_{t\geq0}$ by $e^{- tA_{\alpha}}=\mathcal{F}^{-1}e^{-\mu t|\xi|^{2\alpha}}\mathcal{F}$.
 \begin{lem}\label{lem:ghs}
The family $\{e^{-tA_{\alpha}}\}_{t\geq0}$ forms a uniformly bounded and analytic $C_{0}$-semigroup on $L^{p}_{\beta}$. Furthermore, for each $k\in\mathbb{Z}^{+}$, the strong $k$-th derivative of $e^{-tA_{\alpha}}$ satisfies
\begin{equation*}
 \frac{ d^{k}}{dt^{k}}e^{-tA_{\alpha}}f=(-1)^{k}A_{\alpha}^{k}e^{-tA_{\alpha}}f,\;\;\forall\; f\in L^{p}_{\beta}.
\end{equation*}
In addition, the $L^{p}_{\beta}$-valued function $t\mapsto A_{\alpha}^{k}e^{-tA_{\alpha}}f$ is strongly continuous on $(0,\infty)$.
\end{lem}
 \begin{proof}
Let $h(\xi)=e^{-\mu |\xi|^{2\alpha}}$. Then $h\in C_{b}(\mathbb{R}^{N})\cap C^{\infty}(\mathbb{R}^{N}\setminus\{0\})$ and $h(0)=1$, and
\begin{align*}
&|h(\xi)-1|\leq C\min \{1,\mu|\xi|^{2\alpha}\},\;\;\forall\;\xi\in\mathbb{R}^{N},\\
&|\partial^{a}h(\xi)|\leq C\min \{1,\mu|\xi|^{2\alpha}\}|\xi|^{-|a|},\;\;\forall\;\xi\in\mathbb{R}^{N}\setminus\{0\},\;\;|a|>0.
\end{align*}
Thus by employing arguments in the companion paper, we can find another constant $C$ independent of $t$ and $\mu$ such that $\||x|^{\beta}e^{-tA_{\alpha}}f\|_{p}\leq C\||x|^{\beta}f\|_{p}$, and $e^{-tA_{\alpha}}f\rightarrow f$ in  $L^{p}_{\beta}$ as $t\rightarrow0^{+}$. This shows the uniform boundedness and $C_{0}$-property of $\{e^{-tA_{\alpha}}\}_{t\geq0}$ on $L^{p}_{\beta}$.

Besides, for each $k\in\mathbb{Z}^{+}$, the function $g_{k}(t,\xi)=\mu^{k} |\xi|^{2k\alpha}e^{-\mu t|\xi|^{2\alpha}}$ satisfies
\begin{align*}
|\partial_{\xi}^{a}g_{k}(t,\xi)|\leq Ct^{-k}|\xi|^{-|a|},\;\;\forall\;\xi\in\mathbb{R}^{N}\setminus\{0\},\;\;|a|\geq0.
\end{align*}
This, by arguments in the companion paper, yields
\begin{align*}
\| |x|^{\beta} A_{\alpha}^{k}e^{-tA_{\alpha}}f\|_{p}\leq \frac{C }{t^{k}}\||x|^{\beta}f\|_{p},\;\;\forall\;t>0.
\end{align*}
Consequently, the semigroup $e^{-tA_{\alpha}}$ can be extended to an analytic semigroup in a complex sector containing the right half-real axis.

The rest of the proposition is an immediate consequence of the properties of analytic semigroups
 (refer to \cite[\S 1.3]{he1981}).
\end{proof}

\begin{rem}
The denseness of $D(A_{\alpha})$ in $L^{p}_{\beta}$ is a direct  consequence of Lemma \ref{lem:ghs}. The denseness of $R(A_{\alpha})$ in $L^{p}_{\beta}$ can be proved by showing that the annihilator of $R(A_{\alpha})$ in $L_{p'}^{-\beta}$ is $\{0\}$. We omit the details here.
\end{rem}

Let $X,Y$ be two Banach spaces continuously embedded in a common topological linear space, and let $A:D(A)\rightarrow X$ be a closed linear operator with dense domain $D(A)\subseteq X$. Suppose that $-A$ generates a $C_{0}$-semigroup $\{e^{-tA}\}_{t\geq0}$ on $X$. Given $0<T \leq\infty$,
we consider the following Cauchy problem for the abstract linear evolution equation
\begin{equation}\label{eqn:evo}
  \partial_{t}u(t)+Au=f(t),\;\;t>0;\;\;u(0)=u_{0}.
\end{equation}
Here $u_{0}$ belongs to $Y$, and the inhomogeneous term $f$ lies in $L_{\mathrm{loc}}^{1}(0,T;X)$.

We say a $Y$-valued function $u$ is a strong solution of \eqref{eqn:evo} on the interval $[0,T)$, if $u$ satisfies the following conditions:
(i) $u$ is strongly continuous on $[0,T)$ in the norm of $Y$, or symbolically $u\in C([0,T);Y)$, and $u(0)=u_{0}$;
(ii) the strong derivative $\partial_{t}u$ exists in $X$ and $u(t)\in D(A)$ for a.e. $t\in(0,T)$, and $\partial_{t}u,Au\in L_{\mathrm{loc}}^{1}(0,T;X)$;
(iii) the equation \eqref{eqn:evo} is verified in $X$ for a.e. $t\in(0,T)$.

It is straightforward to verify that every strong solution to  \eqref{eqn:evo} takes the following form
 \begin{equation}\label{sl:mild}
   u(t)=e^{-tA}u_{0}+\int_{0}^{t}e^{-(t-\tau)A}f(\tau)d\tau=:e^{-tA}u_{0}+(\Phi f)(t).
 \end{equation}
Consequently, it is at least a mild solution to \eqref{eqn:evo}.

\begin{rem}
Lemma \ref{lem:ghs} shows that, for every $u_{0}\in L^{p}_{\beta}$, the function $u=e^{-tA_{\alpha}}u_{0}$ is a strong solution of \eqref{eqn:evo} on $[0,\infty)$ with $X=Y=L^{p}_{\beta}$, $A=A_{\alpha}$ and $f(t)=0$ for all $t>0$.
\end{rem}

In order to derive the analyticity of the semigroup $\{e^{-tA_{\alpha}}\}_{t\geq0}$ on $\dot{B}_{p,q}^{s,\beta}$, we need the following estimate. It is a natural extension of \cite[Lemma 2.4]{bcd2011} to weighted spaces. It can be proved by weighted convolution inequalities from the companion paper, and we omit the proof here.
\begin{lem}\label{lem:seg}
 Let $\mathcal{C}$ be an annulus. Then there exist two positive constants $C,c$ such that for any $p,q,\beta,\gamma$ fulfilling \eqref{cd:exp} and any $\nu\geq0$, the estimate
 \begin{align}\label{est:gsg}
\|(-\Delta)^{\nu}e^{-tA_{\alpha}}u_{0}\|_{L_{q}^{\gamma}}\leq C\lambda^{\delta+2\nu}e^{-c\mu t\lambda^{2\alpha}}\|u_{0}\|_{L^{p}_{\beta}}
 \end{align}
holds for all $\lambda>0$ and all smooth functions $u_{0}$ with $\textrm{supp}\;\widehat{u}_{0}\subseteq \lambda \mathcal{C}$, where $\delta=\beta-\gamma+N/p-N/q$.
\end{lem}

From \eqref{est:gsg}, one naturally deduces that
 \begin{align}\label{est:sem}
\|(-\Delta)^{\nu}e^{-tA_{\alpha}}u_{0}\|_{\dot{B}_{q,r}^{s,\gamma}}\leq C\|u_{0}\|_{\dot{B}_{p,r}^{s+\delta+2\nu,\beta}}
 \end{align}
 for all $s\in\mathbb{R}$, $r\in[1,\infty]$ with $(s,q,\gamma)$ satisfying \eqref{cd:spbr}. Taking $\nu=0$, $q=p$ and $\gamma=\beta$ in \eqref{est:sem}, we obtain the uniform boundedness of $\{e^{-tA_{\alpha}}\}_{t\geq0}$ on $\dot{B}_{p,r}^{s,\beta}$. We further note that, if $r<\infty$, then for every $u_{0}\in\dot{B}_{p,r}^{s,\beta}$, the function $t\mapsto e^{-tA_{\alpha}}u_{0}$ is strongly continuous in $\dot{B}_{p,r}^{s,\beta}$ on $[0,\infty)$. This implies that $\{e^{-tA_{\alpha}}\}_{t\geq0}$ is a $C_{0}$-semigroup on $\dot{B}_{p,r}^{s,\beta}$.

From \cite [Lemma 2.35]{bcd2011}, we have for any $\lambda\geq1$ and $\nu,\kappa>0$, the bound
\begin{equation}\label{ine:2.1}
\sup_{t>0}\sum_{j\in\mathbb{Z}}(\lambda^{j}t)^{\nu}e^{-\kappa t\lambda^{j}}<\infty.
\end{equation}
holds. Using this inequality in \eqref{est:gsg}, we deduce that
\begin{equation*}
\|A_{\alpha}e^{-tA_{\alpha}}u_{0}\|_{\dot{B}_{p,r}^{s,\beta}}\leq \frac{k_{1}}{t}\|u_{0}\|_{\dot{B}_{p,r}^{s,\beta}},\;\;t>0,
\end{equation*}
which yields the analyticity of $\{e^{-tA_{\alpha}}\}_{t\geq0}$ on $\dot{B}_{p,r}^{s,\beta}$. Consequently, $t\mapsto e^{-tA_{\alpha}}u_{0}$ is a strong solution to \eqref{eqn:evo} with zero nonhomogeneity and $X=Y=\dot{B}_{p,r}^{s,\beta}$; its strong time derivative belongs to $ L^{1,\infty}(\dot{B}_{p,r}^{s,\beta})$, and satisfies
\begin{equation}\label{est:det1}
  \|\partial_{t}e^{-tA_{\alpha}}u_{0}\|_{L^{1,\infty}(\dot{B}_{p,r}^{s,\beta})}+\|A_{\alpha}e^{-tA_{\alpha}}u_{0}\|_{L^{1,\infty}(\dot{B}_{p,r}^{s,\beta})}\leq k_{1}\|u_{0}\|_{\dot{B}_{p,r}^{s,\beta}},\;\;t>0.
\end{equation}
For convenience, hereinafter, the labeled constant $k_{1}$ is taken to be uniform in all estimates involving $e^{-tA_{\alpha}}u_{0}$, regardless of variations of the relevant indices $s,p,\beta,r$.

The next proposition extends the results in \cite{ks2019,zcz2024}.
 \begin{prop}\label{prop:1.1}
Let $1\leq r\leq\infty$, $s_{0},s\in \mathbb{R}$, $1<\rho<\infty$, $1<p_{0}\leq p<\infty$ and $-N/p<\beta\leq\beta_{0}<N/p_{0}'$ satisfy
 \begin{align}
\label{cd:spb1}&s-\frac{N}{p}-\beta<s_{0}-\frac{N}{p_{0}}-\beta_{0}<s-\frac{N}{p}-\beta+2\alpha\;\;\mathrm{and}\\
\label{cd:spb2}&s-\frac{N}{p}-\beta+2\alpha-\frac{2\alpha}{\rho}=s_{0}-\frac{N}{p_{0}}-\beta_{0}.
 \end{align}
 For each $0\leq\varepsilon<\alpha/\rho$, set $\rho_{\varepsilon}=(1/\rho-\varepsilon/\alpha)^{-1}$. Then
for all $u_{0}\in \dot{B}_{p_{0},r}^{s_{0},\beta_{0}}$, we have
 \begin{equation*}
 e^{-tA_{\alpha}}u_{0}\in L^{\rho_{\varepsilon},r}(\dot{B}_{p,1}^{s+2(\alpha-\varepsilon),\beta}),
 \end{equation*}
along with the estimate
\begin{equation}\label{ine:exp1}
\|e^{-tA_{\alpha}}u_{0}\|_{L^{\rho_{\varepsilon},r}(\dot{B}_{p,1}^{s+2(\alpha-\varepsilon),\beta})}\leq k_{1}\mu^{-1/\rho_{\varepsilon}}\|u_{0}\|_{\dot{B}_{p_{0},r}^{s_{0},\beta_{0}}}.
\end{equation}
\end{prop}

\begin{proof} By Lemma \ref{lem:seg}, we obtain
\begin{align*}
\|\dot{\Delta}_{j}e^{-tA_{\alpha}}u_{0}\|_{L^{p}_{\beta}}\leq C2^{j\delta_{0}}e^{-c \mu t2^{2\alpha j}}\|\dot{\Delta}_{j}u_{0}\|_{L_{p_{0}}^{\beta_{0}}},
\end{align*}
where $\delta_{0}=\beta_{0}-\beta+N/p_{0}-N/p$.
Applying \eqref{ine:2.1} together with relation \eqref{cd:spb2}, we further deduce
\begin{equation}\label{est:bg}\begin{aligned}
\|e^{-tA_{\alpha}}u_{0}\|_{\dot{B}_{p,1}^{s+2(\alpha-\varepsilon),\beta}}&\leq C(\mu t)^{-1/\rho_{\varepsilon}}\sum_{j\in\mathbb{Z}}(\mu t2^{2\alpha j})^{1/\rho_{\varepsilon}}e^{-c\mu t2^{2\alpha j}}2^{js_{0}}\|\dot{\Delta}_{j}u_{0}\|_{L_{p_{0}}^{\beta_{0}}}\\
 &\leq  C(\mu t)^{-1/\rho_{\varepsilon}}\|u_{0}\|_{\dot{B}_{p_{0},\infty}^{s_{0},\beta_{0}}}.
 \end{aligned}\end{equation}
Consequently, $e^{-tA_{\alpha}}u_{0}\in L^{\rho_{\varepsilon},\infty}(\dot{B}_{p,1}^{s+2\alpha,\beta})$, and
\begin{align}\label{ine:exp2}
 \|e^{-tA_{\alpha}}u_{0}\|_{L^{\rho_{\varepsilon},\infty}(\dot{B}_{p,1}^{s+2(\alpha-\varepsilon),\beta})}\leq C\mu^{-1/\rho_{\varepsilon}}\|u_{0}\|_{\dot{B}_{p_{0},\infty}^{s_{0},\beta_{0}}}.
 \end{align}
Now, we pick $s_{1}<s_{0}<s_{2}$ such that either $s_{1}$ or $s_{2}$ in place of $s_{0}$ satisfies condition \eqref{cd:spb1}. For $i=1,2$, define $\varrho_{i}=2\alpha/(s-s_{i}+2(\alpha-\varepsilon)+\delta_{0})$. Then estimate (\ref{ine:exp2}) holds with $\varrho_{i}$, $s_{i}$ replacing $\rho_{\varepsilon}$, $s_{0}$, respectively. Suppose $s_{0}=(1-\lambda)s_{1}+\lambda s_{2}$ for some $\lambda\in(0,1)$, one then has $1/\rho_{\varepsilon}=(1-\lambda)/\varrho_{1}+\lambda/\varrho_{2}$. By the interpolation identities \eqref{int:bh} and \eqref{rel:int}, we arrive at the second bound (\ref{ine:exp1}).
\end{proof}

\begin{rem}
 A strengthened version of \eqref{est:det1} can be derived from \eqref{ine:exp1} immediately, that is
\begin{equation}\label{est:det2}
  \|\partial_{t}e^{-tA_{\alpha}}u_{0}\|_{L^{\rho,r}(\dot{B}_{p,1}^{s,\beta})}+\|A_{\alpha}e^{-tA_{\alpha}}u_{0}\|_{L^{\rho,r}(\dot{B}_{p,1}^{s,\beta})}\leq k_{1}\mu^{1-1/\rho}\|u_{0}\|_{\dot{B}_{p_{0},r}^{s_{0},\beta_{0}}}.
\end{equation}

\end{rem}

The second part of this section is devoted to the maximal regularity in Lorentz spaces for the semigroup $\{e^{-tA_{\alpha}}\}_{t\geq0}$ over weighted function spaces. Firstly, based on the foregoing discussions on $A_{\alpha}$ and $L^{p}_{\beta}$, we can follow the same arguments of \cite{zcz2024}
to establish the $L^{\rho}$-maximal regularity of $A_{\alpha}$ on the space $L^{p}_{\beta}$. It says that for every $f\in L_{T}^{\rho}(L^{p}_{\beta})$, problem \eqref{eqn:evo} with zero initial data has a unique strong solution $u\in C([0,T);L^{p}_{\beta})\cap L_{T}^{\rho}(\dot{H}_{p}^{2\alpha,\beta})$ with $\partial_{t}u\in L_{T}^{\rho}(L^{p}_{\beta})$. Both $u$ and $\partial_{t}u$ satisfy the following estimate
\begin{equation*}
  \int_{0}^{T}\|\partial_{t}u(t)\|_{L^{p}_{\beta}}^{\rho}dt+\mu^{\rho}\int_{0}^{T}\|(-\Delta)^{\alpha}u(t)\|_{L^{p}_{\beta}}^{\rho}dt\leq C^{\rho}\int_{0}^{T}\|f(t)\|_{L^{p}_{\beta}}^{\rho}dt,
\end{equation*}
where the constant $C>0$ is free from $T$ and $f$, and depends on $\rho$ uniformly on any compact subinterval of $(1,\infty)$.

For any index $s$ satisfying $s<\beta+N/p$, since the operator $\Lambda^{s}$ is an isomorphism from $\dot{H}_{p}^{s,\beta}$ onto $L^{p}_{\beta}$ with inverse $\Lambda^{-s}$, we can readily extend the $L^{\rho}$-maximal regularity of $A_{\alpha}$ from $L^{p}_{\beta}$ to $\dot{H}_{p}^{s,\beta}$. Then in view of \eqref{int:bh},  we can use the interpolation method  to derive the $L^{\rho}$-maximal regularity of $A_{\alpha}$ on $\dot{B}_{p,q}^{s,\beta}$ subject to condition \eqref{cd:spbr}. Finally, applying interpolation once more alongside \eqref{rel:int}, we establish the weighted-case Lorentz--Besov maximal regularity of $A_{\alpha}$. Precisely, for every $f\in L_{T}^{\rho,r}(\dot{B}_{p,q}^{s,\beta})$ with $1\leq r\leq\infty$, the function $u=\Phi f$ is the strong solution to \eqref{eqn:evo} with the homogeneous initial data and verifies $u\in C([0,T);\dot{B}_{p,q}^{s,\beta})\cap L_{T}^{\rho,r}(\dot{B}_{p,q}^{s+2\alpha,\beta})$, $\partial_{t}u\in L_{T}^{\rho,r}(\dot{B}_{p,q}^{s,\beta})$ along with the following estimate
\begin{equation}\label{est:mlr}
  \|\partial_{t}u\|_{L_{T}^{\rho,r}(\dot{B}_{p,q}^{s,\beta})}+\mu\|(-\Delta)^{\alpha}u\|_{L_{T}^{\rho,r}(\dot{B}_{p,q}^{s,\beta})}\leq C\|f\|_{L_{T}^{\rho,r}(\dot{B}_{p,q}^{s,\beta})},
\end{equation}
where the constant $C>0$ is independent of $T$ and $f$.

Thanks to the strong continuity of the semigroup $\{e^{-tA_{\alpha}}\}_{t\geq0}$ on $\dot{B}_{p,r}^{s,\beta}$, one readily verifies that the function $t\mapsto(\Phi f)(t)$ is strongly continuous in $\dot{B}_{p,r}^{s,\beta}$ on the interval $[0,T)$. Further properties of $\Phi f$ are stated below.
\begin{prop}\label{prop:1.2}
Let $1\leq q\leq\infty$, $s_{1},s\in \mathbb{R}$, $1<\rho_{1}<\rho<\infty$, $1<p_{1}\leq p<\infty$  and $-N/p<\beta\leq\beta_{1}<N/p_{1}'$ fulfill
 \begin{align}
\label{cd:spb3}&s-\frac{N}{p}-\beta<s_{1}-\frac{N}{p_{1}}-\beta_{1}<s-\frac{N}{p}-\beta+2\alpha\;\;\mathrm{and}\\
\label{cd:spb4}&s-\frac{N}{p}-\beta-\frac{2\alpha}{\rho}=s_{1}-\frac{N}{p_{1}}-\beta_{1}-\frac{2\alpha}{\rho_{1}}.
 \end{align}
For each $0\leq\varepsilon<\alpha/\rho$, we set $\kappa_{\varepsilon}=(1+1/\rho_{\varepsilon}-1/\rho_{1})^{-1}$. If $f\in L_{T}^{\rho_{1},r}(\dot{B}_{p_{1},\infty}^{s_{1},\beta_{1}})$, then $\Phi f\in L_{T}^{\rho_{\varepsilon},r}(\dot{B}_{p,1}^{s+2(\alpha-\varepsilon),\beta})$, and
\begin{equation}\label{est:phf}
 \|\Phi f\|_{L_{T}^{\rho_{\varepsilon},q}(\dot{B}_{p,1}^{s+2(\alpha-\varepsilon),\beta})}\leq C\mu^{-1/\kappa_{\varepsilon}}\|f\|_{ L_{T}^{\rho_{1},q}(\dot{B}_{p_{1},\infty}^{s_{1},\beta_{1}})},
\end{equation}
where the constant $C>0$ is independent of $f$, $\mu$, $\varepsilon$ and $T$.
\end{prop}
\begin{proof}
For any $0<t<T$, a slight modification of \eqref{est:bg} yields
\begin{align*}
   \|(\Phi f)(t)\|_{\dot{B}_{p,1}^{s+2(\alpha-\varepsilon),\beta}}&\leq C\mu^{-1/\kappa_{\varepsilon}}\int_{0}^{t}(t-\tau)^{-1/\kappa_{\varepsilon}}\|f(\tau)\|_{\dot{B}_{p_{1},\infty}^{s_{1},\beta_{1}}}d\tau\\
   &=C\mu^{-1/\kappa_{\varepsilon}}\int_{\mathbb{R}}h(t-\tau)\|f(\tau)\|_{\dot{B}_{p_{1},\infty}^{s_{1},\beta_{1}}}1_{[0,T)}(\tau)d\tau
 \end{align*}
 where  $h(t)=t^{-1/\kappa_{\varepsilon}}1_{[0,\infty)}(t)\in L^{\kappa_{\varepsilon},\infty}(\mathbb{R})$. From the equality $1+1/\rho_{\varepsilon}=1/\kappa_{\varepsilon}+1/\rho_{1}$, applying the refined Young's inequality (cf. \cite[\S 1.1.3]{bcd2011}), we have
 \begin{align}\label{est:rho}
\|\Phi f\|_{L_{T}^{\rho_{\varepsilon}}(\dot{B}_{p,1}^{s+2(\alpha-\varepsilon),\beta})}&\leq C\mu^{-1/\kappa_{\varepsilon}}\big\|\|f\|_{\dot{B}_{p_{1},\infty}^{s_{1},\beta_{1}}} 1_{[0,T)}\big\|_{L^{\rho_{1}}(\mathbb{R})}\\
&=C\mu^{-1/\kappa_{\varepsilon}}\|f\|_{ L_{T}^{\rho_{1}}(\dot{B}_{p_{1},\infty}^{s_{1},\beta_{1}})}.
\end{align}

Take $\varrho_{1}<\rho_{\varepsilon}<\varrho_{2}$ and $\varsigma_{1}<\rho_{1}<\varsigma_{2}$  such  that $1+1/\varrho_{i}=1/\kappa_{\varepsilon}+1/\varsigma_{i}$, $i=1,2$. Under this setup, estimate \eqref{est:rho} remains valid with $\varrho_{i},\varsigma_{i}$ replacing $\rho_{\varepsilon},\rho_{1}$ for $i=1,2$, respectively. There exists $0<\lambda<1$ satisfying $1/\rho_{\varepsilon}=(1-\lambda)/\varrho_{1}+\lambda/\varrho_{2}$ and $1/\rho_{1}=(1-\lambda)/\varsigma_{1}+\lambda/\varsigma_{2}$. Combining interpolation arguments and \eqref{rel:int}, we finally arrive at estimate (\ref{ine:exp2}).
\end{proof}

Combining Proposition \ref{prop:1.1} and  \ref{prop:1.2}, we deduce that
\begin{prop}\label{prop:2.2}
Under assumptions \eqref{cd:spb1}, \eqref{cd:spb2},  \eqref{cd:spb3} and  \eqref{cd:spb4} on the involved exponents, if  $u_{0}\in \dot{B}_{p_{0},q}^{s_{0},\beta_{0}}$ and $f\in L_{T}^{\rho_{1},q}(\dot{B}_{p_{1},\infty}^{s_{1},\beta_{1}})$, then the mild solution $u$ to \eqref{eqn:evo}, defined by \eqref{sl:mild}, exists in $L_{T}^{\rho_{\varepsilon},r}(\dot{B}_{p,1}^{s+2(\alpha-\varepsilon),\beta})$, and satisfies
\begin{equation}\label{est:msl}
 \mu^{1/\rho_{\varepsilon}}\|u\|_{L_{T}^{\rho_{\varepsilon},q}(\dot{B}_{p,1}^{s+2(\alpha-\varepsilon),\beta})}\leq k_{1}\|u_{0}\|_{\dot{B}_{p_{0},q}^{s_{0},\beta_{0}}}+C\mu^{1/\rho_{1}-1}\|f\|_{ L_{T}^{\rho_{1},q}(\dot{B}_{p_{1},\infty}^{s_{1},\beta_{1}})}.
\end{equation}
\end{prop}

\section{Global Well-Posedness for the Fractional Generalized Navier--Stokes System}\label{sec:wellposedness}

We first notice that system \eqref{eqn:gns} is invariant under the following scaling transformations
\begin{align}
u_{\lambda}(x,t)=\lambda^{2\alpha-1}u(\lambda x,\lambda^{2\alpha}t),\;\pi_{\lambda}(x,t)=\lambda^{4\alpha-2}\pi(\lambda x,\lambda^{2\alpha}t).
\end{align}
By invoking \eqref{equ:ule}, we know that $\|u_{0}\|_{\dot{B}_{p,r}^{\beta+N/p-2\alpha+1,\beta}}$, $\|u\|_{L^{\rho}(0,\infty;\dot{B}_{p,r}^{\beta+N/p-2\alpha+1+2\alpha/\rho,\beta})}$ and consequently $\|u\|_{L^{\rho,q}(0,\infty;\dot{B}_{p,r}^{\beta+N/p-2\alpha+1+2\alpha/\rho,\beta})}$ are all invariant under the transformation $u_{0}\mapsto\lambda^{2\alpha-1}u_{0}(\lambda \cdot)$ and $u\mapsto u_{\lambda}$ respectively. Accordingly, $\dot{B}_{p,r}^{\beta+N/p-2\alpha+1,\beta}$, $L^{\rho}(0,\infty;\dot{B}_{p,r}^{\beta+N/p-2\alpha+1+2\alpha/\rho,\beta})$ and  $L^{\rho,q}(0,\infty;\dot{B}_{p,r}^{\beta+N/p-2\alpha+1+2\alpha/\rho,\beta})$ are called critical function spaces.

We now investigate global solvability for the generalized Navier--Stokes equations \eqref{eqn:gns} in critical function spaces.
We begin with the estimates for the convection term $u\cdot\nabla v$.
\begin{prop}\label{prop:3.1}
Assume the exponents $\alpha,p,\rho,\beta,\varepsilon$ satisfy Hypothesis $\mathrm{(H_{1})}$ stated below:
\begin{itemize}
  \item $1/2<\alpha<1+N/2$;
  \item $p>1$ and $\rho>2$ such that
  \begin{equation*}
    2\alpha-2<\frac{N}{p}<2\alpha\;\;\textrm{and}\;\;2\alpha-1-\frac{N}{2p}<\frac{2\alpha}{\rho}\leq2\alpha-1;
  \end{equation*}
  \item $0<\beta<2\alpha-N/p$ and $0\leq\varepsilon<\varepsilon_{0}$, where
  \begin{equation*}
    \varepsilon_{0}=\min\big\{\frac{\alpha}{\rho},\frac{1}{2}\big(\beta+\frac{N}{p}\big)-2\alpha+1+\frac{2\alpha}{\rho}\big\}.
    \end{equation*}
\end{itemize}
Set
\begin{align*}
s=\beta+\frac{N}{p}+\frac{2\alpha}{\rho}-4\alpha+1,\;\;s_{1}=\beta+\frac{N}{p}+\frac{2\alpha}{\rho_{1}}-4\alpha+1=s+\frac{2\alpha}{\rho}-2\varepsilon,
\end{align*}
where $1/\rho_{1}=1/\rho+1/\rho_{\varepsilon}$ and $1/\rho_{\varepsilon}=1/\rho-\varepsilon/\alpha$ with $\rho_{0}=\rho$.
Then for any $1\leq q\leq\infty$ and any $u,v\in L_{T}^{\rho,q}(\dot{B}_{p,1}^{s+2\alpha})\cap L_{T}^{\rho_{\varepsilon},q}(\dot{B}_{p,1}^{s+2(\alpha-\varepsilon)})$ with $\mathrm{div}u=0$, we have $u\cdot\nabla v\in L^{\rho_{1},q}(0,T;\dot{B}_{p,1}^{s_{1},\beta})$, and
\begin{equation}\label{est:m1}\begin{aligned}
\|u\cdot\nabla v\|_{L_{T}^{\rho_{1},q}(\dot{B}_{p,1}^{s_{1},\beta})}&\leq C\big(\|u\|_{L_{T}^{\rho,q}(\dot{B}_{p,1}^{s+2\alpha,\beta})}\|v\|_{L_{T}^{\rho_{\varepsilon},q}(\dot{B}_{p,1}^{s+2(\alpha-\varepsilon),\beta})}\\
&\qquad+\|v\|_{L_{T}^{\rho,q}(\dot{B}_{p,1}^{s+2\alpha,\beta})}\|u\|_{L_{T}^{\rho_{\varepsilon},q}(\dot{B}_{p,1}^{s+2(\alpha-\varepsilon),\beta})}\big),
\end{aligned}\end{equation}
where the constant $C>0$ is independent of $T$, $u$ and $v$.
\end{prop}
\noindent{\it Proof} : For a.e. $t\in(0,T)$, one can deduce from \eqref{ine:uv1} that
\begin{align*}
&\qquad\|u(t)\cdot\nabla v(t)\|_{\dot{B}_{p,1}^{s_{1},\beta}}\leq C\|u(t)\otimes v(t)\|_{\dot{B}_{p,1}^{1+s_{1},\beta}}\\
&\leq C\big(\|u(t)\|_{\dot{B}_{p/\nu,\infty}^{-\varepsilon_{1},\nu\beta}}\|v(t)\|_{\dot{B}_{p/(1-\nu),1}^{1+s_{1}+\varepsilon_{1},(1-\nu)\beta}}
+\|v(t)\|_{\dot{B}_{p/\nu,\infty}^{-\varepsilon_{1},\nu\beta}}\|u(t)\|_{\dot{B}_{p/(1-\nu),1}^{1+s_{1}+\varepsilon_{1},(1-\nu)\beta}}\big)\\
&\leq C\big(\|u(t)\|_{\dot{B}_{p,1}^{(1-\nu)N/p +(1-\nu)\beta-\varepsilon_{1},\beta}}\|v(t)\|_{\dot{B}_{p,1}^{1+s_{1}+\varepsilon_{1}+\nu N/p+\nu\beta,\beta}}\\
&\qquad+\|v(t)\|_{\dot{B}_{p,1}^{(1-\nu)N/p +(1-\nu)\beta-\varepsilon_{1},\beta}}\|u(t)\|_{\dot{B}_{p,1}^{1+s_{1}+\varepsilon_{1}+\nu N/p+\nu\beta,\beta}}\big)\\
&\leq C(\|u(t)\|_{\dot{B}_{p,1}^{s+2(\alpha-\varepsilon),\beta}}\|v(t)\|_{\dot{B}_{p,1}^{s+2\alpha,\beta}}+\|v(t)\|_{\dot{B}_{p,1}^{s+2(\alpha-\varepsilon),\beta}}\|u(t)\|_{\dot{B}_{p,1}^{s+2\alpha,\beta}}),
\end{align*}
where  $0<\nu<1/2$ such that
\begin{equation*}
  \varepsilon_{1}=2(\alpha+\varepsilon)-1-\frac{2\alpha}{\rho}-\nu\big(\frac{N}{p}-\beta\big)>0.
\end{equation*}
Then by invoking Lemma \ref{lem:pfg} with the aid of the equality $1/\rho_{1}=1/\rho_{\varepsilon}+1/\rho$, we reach the desired inequality \eqref{est:m1} easily. \hfill $\Box$

Performing the Leray projection $\mathcal{P}$ on both sides of the GNS system \eqref{eqn:gns}, we derive a Cauchy problem of the abstract evolution equation
\begin{equation}\label{eqn:gns1}
\partial_{t}u+A_{\alpha}u=-\mathcal{P}(u\cdot\nabla u),\;\;t>0,\;\;u(0)=u_{0}.
\end{equation}

\begin{thm}\label{thm:1.1}
In addition to Hypothesis $\mathrm{(H_{1})}$, let $1<p_{0}\leq p$, $\beta\leq\beta_{0}<N/p_{0}'$, $1\leq q<\infty$, and set
\begin{equation*}
  s_{0}=\beta_{0}+\frac{N}{p_{0}}-2\alpha+1.
\end{equation*}
Then there exists a small number $\eta>0$ such that for any solenoidal vector field $u_{0}\in\dot{B}_{p_{0},q}^{s_{0},\beta_{0}}$ with $\|u_{0}\|_{\dot{B}_{p_{0},q}^{s_{0},\beta_{0}}}\leq\eta\mu$, the $\mathrm{GNS}$ system \eqref{eqn:gns} admits a unique strong solution $(u,\nabla\pi)$ on the whole interval $[0,\infty)$. This solution lies in the space
\begin{equation*}
  (L^{\rho_{\varepsilon},q}(\dot{B}_{p,1}^{s+2(\alpha-\varepsilon),\beta})\cap C([0,+\infty);\dot{B}_{p,q}^{s+2\alpha-2\alpha/\rho,\beta}))\times L^{\rho_{1},q}(\dot{B}_{p,1}^{s_{1},\beta})
\end{equation*}
with $(-\Delta)^{\alpha}u,\partial_{t}u\in L^{\rho_{1},q}(\dot{B}_{p,1}^{s_{1},\beta})$ and satisfies the following estimates:
\begin{align*}
&\mu^{1/\rho_{\varepsilon}}\|u\|_{L^{\rho_{\varepsilon},q}(\dot{B}_{p,1}^{s+2(\alpha-\varepsilon),\beta})}+\mu^{1/\rho_{1}}\|(-\Delta)^{\alpha}u\|_{L^{\rho_{1},q}(\dot{B}_{p,1}^{s_{1},\beta})})\leq C\|u_{0}\|_{\dot{B}_{p_{0},q}^{s_{0},\beta_{0}}},\\
&\mu^{1/\rho_{1}}\big(\|\partial_{t}u\|_{L^{\rho_{1},q}(\dot{B}_{p,1}^{s_{1},\beta})}+\|\nabla\pi\|_{L^{\rho_{1},q}(\dot{B}_{p,1}^{s_{1},\beta})}\big)\leq C\mu\|u_{0}\|_{\dot{B}_{p_{0},q}^{s_{0},\beta_{0}}},
\end{align*}
where the parameter $\varepsilon$ is specified in $\mathrm{(H_{1})}$, and the constant $C>0$ is independent of $u_{0}$.
\end{thm}
\begin{proof}
Denote by $\mathcal{X}=L^{\rho_{\varepsilon},q}(\dot{B}_{p,1}^{s+2(\alpha-\varepsilon),\beta})\cap L^{\rho,q}(\dot{B}_{p,1}^{s+2\alpha,\beta})$ with the norm
\begin{align*}
\|u\|_{\mathcal{X}}=\mu^{1/\rho_{\varepsilon}}\|u\|_{L^{\rho_{\varepsilon},q}(\dot{B}_{p,1}^{s+2(\alpha-\varepsilon),\beta})}
+\mu^{1/\rho}\|u\|_{L^{\rho,q}(\dot{B}_{p,1}^{s+2\alpha,\beta})}
\end{align*}
and define a nonlinear map $\Gamma$ on $\mathcal{X}$:
\begin{equation*}
\Gamma u=e^{-tA_{\alpha}}u_{0}-\Phi(\mathcal{P}(u\cdot\nabla u)).
\end{equation*}

Take any $u,v\in\mathcal{X}$. By employing Propositions \ref{prop:2.2} and \ref{prop:3.1}, we can deduce that
\begin{equation}\label{est:gu}\begin{aligned}
\|\Gamma u\|_{\mathcal{X}}&\leq k_{1}\|u_{0}\|_{\dot{B}_{p_{0},q}^{s_{0},\beta_{0}}}+C\mu^{1/\rho_{1}-1}\|\mathcal{P}(u\cdot\nabla u)\|_{L^{\rho_{1},q}(0,T;\dot{B}_{p,\infty}^{s_{1},\beta})}\\
&\leq  k_{1}\|u_{0}\|_{\dot{B}_{p_{0},q}^{s_{0},\beta_{0}}}
+2k_{2}\mu^{1/\rho_{1}-1}\|u\|_{L_{T}^{\rho,q}(\dot{B}_{p,1}^{s+2\alpha,\beta})}\|u\|_{L_{T}^{\rho_{\varepsilon},q}(\dot{B}_{p,1}^{s+2(\alpha-\varepsilon),\beta})}\\
&\leq  k_{1}\|u_{0}\|_{\dot{B}_{p_{0},q}^{s_{0},\beta_{0}}}+2k_{2}\mu^{-1}\|u\|_{\mathcal{X}}^{2},
\end{aligned}\end{equation}
and
\begin{equation}\label{est:guv}\begin{aligned}
\|\Gamma u-\Gamma v\|_{\mathcal{X}}&\leq C\mu^{1/\rho_{1}-1}\big(\|\mathcal{P}(u\cdot\nabla (u-v))\|_{L^{\rho_{1},q}(0,T;\dot{B}_{p,\infty}^{s_{1},\beta})}\\
&\qquad+\|\mathcal{P}((u-v)\cdot\nabla v))\|_{L^{\rho_{1},q}(0,T;\dot{B}_{p,\infty}^{s_{1},\beta})}\big)\\
&\leq  k_{2}\mu^{-1}(\|u\|_{\mathcal{X}}+\|v\|_{\mathcal{X}})\|u-v\|_{\mathcal{X}},
\end{aligned}\end{equation}
where the labeled constant $k_{2}$ equals the product of the constants $C$ from \eqref{est:msl} and \eqref{est:m1}.

Let $0<\eta<(8k_{1}k_{2})^{-1}$ and $\|u_{0}\|_{\dot{B}_{p_{0},q}^{s_{0},\beta_{0}}}\leq\eta\mu$. These constraints ensure that the quadratic polynomial $2k_{2}\mu^{-1}\lambda^{2}-\lambda+k_{1}\|u_{0}\|_{\dot{B}_{p_{0},q}^{s_{0},\beta_{0}}}$ has two distinct positive real roots, the smaller of which is denoted by $\lambda_{1}$. Clearly, $\lambda_{1}$ satisfies
\begin{equation*}
 k_{1}\|u_{0}\|_{\dot{B}_{p_{0},q}^{s_{0},\beta_{0}}}<\lambda_{1}<2k_{1}\|u_{0}\|_{\dot{B}_{p_{0},q}^{s_{0},\beta_{0}}}<(4k_{2})^{-1}\mu.
\end{equation*}
If we denote by $\mathcal{B}_{1}$ the closed ball of $\mathcal{X}$ centered at 0 with the radius $\lambda_{1}$, then we can deduce from \eqref{est:gu} that
\begin{equation*}
  \|\Gamma u\|_{\mathcal{X}}\leq k_{1}\|u_{0}\|_{\dot{B}_{p_{0},q}^{s_{0},\beta_{0}}}+2k_{2}\mu^{-1}\lambda_{1}^{2}=\lambda_{1}
\end{equation*}
provided $u$ falls in $\mathcal{B}_{1}$. Therefore $\Gamma$ maps $\mathcal{B}_{1}$ into itself. Moreover, if $u,v$ are both in $\mathcal{B}_{1}$, then from \eqref{est:guv}, it follows that
\begin{equation*}
  \|\Gamma u-\Gamma v\|_{\mathcal{X}}\leq 2k_{2}\mu^{-1}\lambda_{1}\|u-v\|_{\mathcal{X}}\leq\frac{1}{2}\|u-v\|_{\mathcal{X}}.
\end{equation*}

Now by invoking the Banach contraction principle, we assert the existence and uniqueness of the fixed point, say $u$, of the operator $\Gamma$. As mentioned above, $u$ is a mild solution of the evolution equation \eqref{eqn:gns1} in the ball $\mathcal{B}_{1}$ of the space $\mathcal{X}$ and satisfies the estimate $\|u\|_{\mathcal{X}}\leq2k_{1}\|u_{0}\|_{\dot{B}_{p_{0},q}^{s_{0},\beta_{0}}}$.

We now analyze the regularity of the mild solution $u$.
 In light of \eqref{est:mlr}, we first have
\begin{equation}\label{est:epu}\begin{aligned}
  &\qquad\|\partial_{t}\Phi(\mathcal{P}(u\cdot\nabla u))\|_{L^{\rho_{1},q}(\dot{B}_{p,1}^{s_{1},\beta})}+\|A_{\alpha}\Phi(\mathcal{P}(u\cdot\nabla u))\|_{L^{\rho_{1},q}(\dot{B}_{p,1}^{s_{1},\beta})}\\
  &\leq C\|\mathcal{P}(u\cdot\nabla u)\|_{L^{\rho_{1},q}(\dot{B}_{p,1}^{s_{1},\beta})}\leq 2k_{2}\mu^{-1/\rho_{1}}\|u\|_{\mathcal{X}}^{2}\leq k_{1}\mu^{1-1/\rho_{1}}\|u_{0}\|_{\dot{B}_{p_{0},q}^{s_{0},\beta_{0}}}.
\end{aligned}\end{equation}
Here the labeled constant $k_{2}$ is also used, without any potential inconsistency arising.

As for $e^{-tA_{\alpha}}u_{0}$, by invoking \eqref{est:det1} and \eqref{est:det2}, we have
  \begin{align*}
    &\|\partial_{t}e^{-tA_{\alpha}}u_{0}\|_{L^{1,\infty}(\dot{B}_{p_{0},q}^{s_{0},\beta_{0}})}
    +\|A_{\alpha}e^{-tA_{\alpha}}u_{0}\|_{L^{1,\infty}(\dot{B}_{p_{0},q}^{s_{0},\beta_{0}})}\leq k_{1}\|u_{0}\|_{\dot{B}_{p_{0},q}^{s_{0},\beta_{0}}},\;\;\textrm{and}\\
    &\|\partial_{t}e^{-tA_{\alpha}}u_{0}\|_{ L^{\rho,q}(\dot{B}_{p,1}^{s,\beta})}
    +\|A_{\alpha}e^{-tA_{\alpha}}u_{0}\|_{ L^{\rho,q}(\dot{B}_{p,1}^{s,\beta})}\leq k_{1}\mu^{1-1/\rho}\|u_{0}\|_{\dot{B}_{p_{0},q}^{s_{0},\beta_{0}}}.
  \end{align*}
Observe that $s<s_{1}<s+2\alpha-2\alpha/\rho$. If we set $\lambda=(\alpha/\rho-\varepsilon)/(\alpha-\alpha/\rho)$, then we have $0<\lambda<1$ and
  \begin{equation*}
    s_{1}=(1-\lambda)s+\lambda\big(s+2\alpha-\frac{2\alpha}{\rho}\big),\quad\frac{1}{\rho_{1}}=\frac{1-\lambda}{\rho}+\lambda.
  \end{equation*}
Consequently, by virtue of \eqref{int:bh} and \eqref{rel:int}, we obtain the following embeddings:
  \begin{align*}
   &\quad L^{\rho,q}(\dot{B}_{p,1}^{s,\beta})\cap L^{1,\infty}(\dot{B}_{p_{0},q}^{s_{0},\beta_{0}})\hookrightarrow\big(L^{\rho,q}(\dot{B}_{p,1}^{s,\beta}),L^{1,\infty}(\dot{B}_{p_{0},q}^{s_{0},\beta_{0}})\big)_{\lambda,1}\\
   &\hookrightarrow \big(L^{\rho,q}(\dot{B}_{p,1}^{s,\beta}),L^{1,\infty}(\dot{B}_{p,q}^{s+2\alpha-2\alpha/\rho,\beta})\big)_{\lambda,1}=L^{\rho_{1},q}(\dot{B}_{p,1}^{s_{1},\beta})\hookrightarrow L^{\rho_{1},1}(\dot{B}_{p,1}^{s_{1},\beta}).
  \end{align*}
  Hence $\partial_{t}e^{-tA_{\alpha}}u_{0}$ and $A_{\alpha}e^{-tA_{\alpha}}u_{0}$ both lie in the space $L^{\rho_{1},q}(\dot{B}_{p,1}^{s_{1},\beta})$, and
  \begin{equation}\label{est:etu}
    \|\partial_{t}e^{-tA_{\alpha}}u_{0}\|_{ L^{\rho_{1},q}(\dot{B}_{p,1}^{s_{1},\beta})}
    +\|A_{\alpha}e^{-tA_{\alpha}}u_{0}\|_{L^{\rho_{1},q}(\dot{B}_{p,1}^{s_{1},\beta})}\leq k_{1}\mu^{1-1/\rho_{1}}\|u_{0}\|_{\dot{B}_{p_{0},q}^{s_{0},\beta_{0}}}.
  \end{equation}

  Combining \eqref{est:epu} and \eqref{est:etu}, we assert that $\partial_{t}u$ and $A_{\alpha}u$  both belong to $L^{\rho_{1},q}(\dot{B}_{p,1}^{s_{1},\beta})$, and
  \begin{equation*}
   \|\partial_{t}u\|_{ L^{\rho_{1},q}(\dot{B}_{p,1}^{s_{1},\beta})}
    +\|A_{\alpha}u\|_{L^{\rho_{1},q}(\dot{B}_{p,1}^{s_{1},\beta})}\leq k_{1}\mu^{1-1/\rho_{1}}\|u_{0}\|_{\dot{B}_{p_{0},q}^{s_{0},\beta_{0}}}.
  \end{equation*}
 Considering that $e^{-tA_{\alpha}}u_{0}$ and $-\Phi(\mathcal{P}(u\cdot\nabla u))$ satisfy \eqref{eqn:evo} in $\dot{B}_{p,1}^{s_{1},\beta}$ for a.e. $t>0$ with $f$ replaced by $0$ for the former and by $-\mathcal{P}(u\cdot\nabla u)$ for the latter, their sum $u$ also satisfies the evolution equation \eqref{eqn:gns1} within the same space $\dot{B}_{p,1}^{s_{1},\beta}$ for a.e. $t>0$.

 To show that $u$ is exactly the strong solution to \eqref{eqn:gns1}, it remains to check the continuity of $u$ in some suitable space. To this end, we first use $s_{1}<s+2\alpha-2\alpha/\rho<s+2\alpha$ to deduce the embedding $\dot{B}_{p,1}^{s_{1},\beta}\cap\dot{B}_{p,1}^{s+2\alpha,\beta}\hookrightarrow\dot{B}_{p,1}^{s+2\alpha-2\alpha/\rho,\beta}$, then invoke the facts $\Phi(\mathcal{P}(u\cdot\nabla u))\in L^{\rho,q}(\dot{B}_{p,1}^{s+2\alpha,\beta})$, $\partial_{t}\Phi(\mathcal{P}(u\cdot\nabla u))\in L^{\rho_{1},q}(\dot{B}_{p,1}^{s_{1},\beta})$, and $\Phi(\mathcal{P}(u\cdot\nabla u))(0)=0$ to derive $\Phi(\mathcal{P}(u\cdot\nabla u))\in C([0,+\infty);\dot{B}_{p,1}^{s+2\alpha-2\alpha/\rho,\beta})$. This, joined with $e^{-tA_{\alpha}}u_{0}\in C([0,+\infty);\dot{B}_{p,q}^{s+2\alpha-2\alpha/\rho,\beta})$, gives the desired continuity property $u\in C([0,+\infty);\dot{B}_{p,q}^{s+2\alpha-2\alpha/\rho,\beta})$.

Let
 \begin{equation}\label{def:npi}
 \nabla \pi=\nabla(-\Delta)^{-1}\mathrm{div}(u\cdot\nabla u)=\mathcal{P}(u\cdot\nabla u)-u\cdot\nabla u.
 \end{equation}
 Then we have $\nabla \pi\in L^{\rho_{1},q}(\dot{B}_{p,1}^{s_{1},\beta})$, and
 \begin{equation*}
  \| \nabla \pi\|_{ L^{\rho_{1},q}(\dot{B}_{p,1}^{s_{1},\beta})}\leq C\|u\cdot\nabla u\|_{ L^{\rho_{1},q}(\dot{B}_{p,1}^{s_{1},\beta})}\leq 2k_{2}\mu^{-1/\rho_{1}}\|u\|_{\mathcal{X}}^{2}\leq  k_{1}\mu^{1-1/\rho_{1}}\|u_{0}\|_{\dot{B}_{p_{0},q}^{s_{0},\beta_{0}}}.
 \end{equation*}
Furthermore, from the definition of $\nabla \pi$, one readily verifies that the pair $(u,\nabla \pi)$ satisfies \eqref{eqn:gns} in $\dot{B}_{p,1}^{s_{1},\beta}$ for a.e. $t>0$. Hence they constitute a strong solution to the GNS system \eqref{eqn:gns}.

Finally, the uniqueness of the strong solution of \eqref{eqn:gns} comes from the uniqueness of the fixed point of $\Gamma$. Thus we have completed the proof.
\end{proof}

Take $N/(2\alpha-1)\leq p_{0}<\infty$ and $\beta_{0}=2\alpha-1-N/p_{0}$, then in light of \ref{emb:bes1}, we have $L_{\beta}^{p_{0}}\hookrightarrow\dot{B}_{p_{0},p_{0}}^{0,\beta_{0}}$. Hence by taking $p=p_{0}$, $q=p$ and $\beta=\beta_{0}$, we have
\begin{thm}\label{cor:gss}
If $u_{0}\in L_{\beta}^{p}$ with zero divergence and $\|u_{0}\|_{L_{\beta}^{p}}\leq \mu\eta$ for some $\eta>0$, then the GNS system \eqref{eqn:gns} admits a unique strong solution $(u,\nabla\pi)\in C([0,+\infty);L_{\beta}^{p})\times L_{\mathrm{loc}}^{1}(\dot{H}_{p}^{2\alpha/\rho_{1}-2\alpha,\beta})$. This solution satisfies the following properties: $u\in L^{\rho_{\varepsilon},p}(\dot{H}_{p}^{2\alpha/\rho-2\varepsilon,\beta})$ and $(-\Delta)^{\alpha}u$, $\partial_{t}u\in L^{\rho_{1},p}(\dot{H}_{p}^{2\alpha/\rho_{1}-2\alpha,\beta})$ for all $0\leq\varepsilon<\varepsilon_{0}$, together with the estimates below:
\begin{align*}
&\mu^{1/\rho_{\varepsilon}}\|u\|_{L^{\rho_{\varepsilon},p}(\dot{H}_{p}^{2\alpha/\rho-2\varepsilon,\beta})}+\mu^{1/\rho_{1}}\|(-\Delta)^{\alpha}u\|_{L^{\rho_{1},p}(\dot{H}_{p}^{2\alpha/\rho_{1}-2\alpha,\beta})})\leq C\|u_{0}\|_{L_{\beta}^{p}},\\
&\mu^{1/\rho_{1}}\big(\|\partial_{t}u\|_{L^{\rho_{1},p}(\dot{H}_{p}^{2\alpha/\rho_{1}-2\alpha,\beta})}+\|\nabla\pi\|_{L^{\rho_{1},p}(\dot{H}_{p}^{2\alpha/\rho_{1}-2\alpha,\beta})}\big)\leq C\mu\|u_{0}\|_{L_{\beta}^{p}}.
\end{align*}
\end{thm}
\begin{proof}
 All conclusions except the assertion $u\in C([0,+\infty);L_{\beta}^{p})$ follow from Theorem \ref{thm:1.1}, with $s=2\alpha/\rho-2\alpha$ and $s_{1}=2\alpha/\rho_{1}-2\alpha$. Moreover, $e^{-tA_{\alpha}}u_{0}\in C([0,+\infty);L_{\beta}^{p})$ and $\Phi(\mathcal{P}(u\cdot\nabla u))\in C([0,+\infty);\dot{B}_{p,1}^{0,\beta})$. Combining these facts with the embedding $\dot{B}_{p,1}^{0,\beta}\hookrightarrow L_{\beta}^{p}$, we obtain $u\in C([0,+\infty);L_{\beta}^{p})$ as their sum.
\end{proof}
\begin{rem}
Note that for $\alpha=1$, the classical Navier--Stokes theory guarantees only local existence of strong solutions for initial data $u_0\in L^p$ with $p>N$. Corollary \ref{cor:gss} shows that initial data in the weighted space $L_{1-N/p}^{p}$ with sufficiently small norm yields global existence of strong solutions, thereby extending the classical theory. As a consequence, we obtain an interesting corollary: a global strong solution to the Navier--Stokes equations exists whenever $u_0\in L^p$ and $\operatorname{supp} u_{0}$ is contained in a ball of sufficiently small radius. This upper bound on the radius is independent of the ball's center, owing to the translation invariance of the Navier--Stokes equations \eqref{eqn:gns}.
\end{rem}

\section{Sufficient Condition for Regularity of Leray-Hopf Weak Solutions}\label{sec:condition}

We first recall the definition of Leray--Hopf weak solutions. Let us
introduce two function spaces, one is $\mathcal{V}=\big\{u\in L^{\infty}(0,\infty;L_{\sigma}^{2}):\Lambda^{\alpha}u\in L^{2}(0,\infty;L^{2})\big\}$ with the norm $\|u\|_{\mathcal{V}}=\|u\|_{L^{\infty}(L^{2})}+\|\Lambda^{\alpha}u\|_{L^{2}(L^{2})}$, the other is $C_{c}^{1}([0,\infty);C_{c,\sigma}^{\infty}(\mathbb{R}^{N}))$ consisting of all vector fields $\phi\in C^{1}([0,\infty);C_{c}^{\infty}(\mathbb{R}^{N}))$ with zero value beyond a compact interval $[0,T]$ and zero divergence for all $t\geq0$.
We say a vector field $u$ is an energy weak solution of the GNS system \eqref{eqn:gns} in the sense of Leray--Hopf, if $u\in\mathcal{V}$, and for any test field $\phi\in C_{c}^{1}([0,\infty);C_{c,\sigma}^{\infty}(\mathbb{R}^{N}))$, the following equality holds:
\begin{align*}
&\qquad\int_{0}^{\infty}\int_{\mathbb{R}^{N}}u(x,t)\cdot\partial_{t}\phi(x,t)dxdt-\mu\int_{0}^{\infty}\int_{\mathbb{R}^{N}}\Lambda^{\alpha}u(x,t)\cdot\Lambda^{\alpha}\phi(x,t)dxdt\\
&=-\int_{0}^{\infty}\int_{\mathbb{R}^{N}}((u(x,t)\otimes u(x,t)):\nabla\phi(x,t)dxdt-\int_{\mathbb{R}^{N}}u_{0}(x)\cdot\phi(x,0)dx,
\end{align*}
where $a\otimes b=(a_{i}b_{j})_{i,j=1}^{N}$ for $a=(a_{i})_{i=1}^{N}$ and $(b_{j})_{j=1}^{N}$, and $A:B=\sum_{i,j=1}^{N}a_{ij}b_{ij}$ for $A=(a_{ij})_{i,j=1}^{N}$ and $B=(b_{ij})_{i,j=1}^{N}$.

Similar to the special case $\alpha=1$, by means of the approximation method, one can prove that for any $\alpha>0$, the GNS system  \eqref{eqn:gns} admits a weak energy solution $u\in\mathcal{V}$ on the whole interval $[0,\infty)$ satisfying the energy inequality (refer to \cite{ho1951,ms1988,ga2000}):
\begin{equation*}
  \|u(t)\|_{2}^{2}+2\mu\int_{0}^{\tau}\|\Lambda^{\alpha}u(\tau)\|_{2}^{2}d\tau\leq \|u_{0}\|_{2}^{2}.
\end{equation*}
For $\alpha\geq(N+2)/4$, the weak solution is unique and regular (cf. \cite{li1969,wu2003}).
In contrast, for $0<\alpha<(N+2)/4$, the uniqueness and regularity of the weak solutions for $N\geq3$ remain a well-known open problem.

In this section, we will give a sufficient condition for the regularity of the weak solution for $1/2<\alpha<(N+2)/4$.
To this end, the extra hypothesis ($H_{2}$) is imposed on the exponents $\alpha,p,p_{1},\beta_{1}$ and $\rho$ as follows:

$H_{2}$: Assume that $1/2<\alpha<(N+2)/4$, $\max\big\{2,4\alpha/N\big\}<\rho<\infty$,
and $2<p<\infty$ such that
\begin{equation*}
  \frac{N}{p}> \max\big\{1-2\alpha+\frac{N}{2},\frac{N}{2}-\alpha\big\}.
\end{equation*}
Let $p_{1}=2p/(p+2)$ and $\beta_{1}=2\alpha-1-N/2$. We also let
\begin{equation*}
s=\frac{N}{p}+\frac{2\alpha}{\rho}-1-N,\;\; s_{1}=\alpha-1-\frac{N}{2}+\frac{N}{p}.
\end{equation*}
Evidently, under hypothesis ($H_{2}$), conditions \eqref{cd:spb3} and \eqref{cd:spb4} with $\beta=\beta_{1}$ and $\rho_{1}=2$ are both satisfied.

\begin{prop}\label{prop:3.2}
Suppose that Hypothesis $\mathrm{(H_{2})}$ is satisfied. Then for any $u\in \mathcal{V}\cap L^{2}_{\beta_{1}}$, the convection term $u\cdot\nabla u$ lies in the space $L^{2}(\dot{B}_{p_{1},2}^{s_{1},\beta_{1}})$, and
\begin{equation}\label{est:con}
 \|u\cdot\nabla u\|_{L^{2}(\dot{B}_{p_{1},2}^{s_{1},\beta_{1}})}\leq C\|u\|_{L^{\infty}(L^{2}_{\beta_{1}})}\|u\|_{L^{2}(\dot{H}^{\alpha})},
\end{equation}
where the constant $C>0$ is free from $u$.
\end{prop}

\begin{proof}
Recall that $L^{2}_{\beta_{1}}\hookrightarrow\dot{B}_{p,\infty}^{-N/2+N/p,\beta_{1}}$ and $L^{2}_{\beta_{1}}\cap\dot{H}^{\alpha}\hookrightarrow \dot{B}_{2,2}^{\alpha}$, and  $\|u\|_{\dot{B}_{p,\infty}^{-N/2+N/p,\beta_{1}}}\leq C\|u\|_{L^{2}_{\beta_{1}}}$ and $\|u\|_{\dot{B}_{2,2}^{\alpha}}\leq C\|\Lambda^{\alpha}u\|_{L^{2}}$. Since $s_{1}>-1$, for a.e. $t>0$ we have
 \begin{align*}
    &\qquad\|u(t)\cdot\nabla u(t)\|_{\dot{B}_{p_{1},2}^{s_{1},\beta_{1}}}\leq C\|u(t)\otimes u(t)\|_{\dot{B}_{p_{1},2}^{s_{1}+1,\beta_{1}}}\\
  &\leq C\|u(t)\|_{\dot{B}_{p,\infty}^{-N/2+N/p,\beta_{1}}}\|u(t)\|_{\dot{B}_{2,2}^{\alpha}}\leq C\|u(t)\|_{L^{2}_{\beta_{1}}}\|u(t)\|_{\dot{H}^{\alpha}},
 \end{align*}
which, together with H\"{o}lder's inequality, yields \eqref{est:con} immediately.
\end{proof}
\begin{rem}
Evidently, estimate \eqref{est:con} remains valid for $\mathcal{P}(u\cdot\nabla u)$.
\end{rem}
Combining Propositions \ref{prop:1.2} and \ref{prop:3.2} with inequality \eqref{est:mlr}, we can derive that
\begin{cor}\label{cor:lrho}
Under all the hypotheses of Proposition \ref{prop:3.2},  we have $\Phi(\mathcal{P}(u\cdot\nabla u))$ lies in $L^{\rho,2}(\dot{B}_{p,1}^{s+2\alpha,\beta_{1}})$, both $A_{\alpha}\Phi(\mathcal{P}(u\cdot\nabla u))$ and $\partial_{t}\Phi(\mathcal{P}(u\cdot\nabla u))$ lie in $L^{2}(\dot{B}_{p_{1},\infty}^{s_{1},\beta_{1}})$, and
\begin{align*}
&\qquad \mu^{1/\kappa}\|\Phi(\mathcal{P}(u\cdot\nabla u))\|_{L^{\rho,2}(\dot{B}_{p,1}^{s+2\alpha,\beta_{1}})}\\
&\qquad+\|A_{\alpha}\Phi(\mathcal{P}(u\cdot\nabla u))\|_{L^{2}(\dot{B}_{p_{1},\infty}^{s_{1},\beta_{1}})}+\|\partial_{t}\Phi(\mathcal{P}(u\cdot\nabla u))\|_{L^{2}(\dot{B}_{p_{1},\infty}^{s_{1},\beta_{1}})}\\
&\leq C\|\mathcal{P}(u\cdot\nabla u)\|_{L^{2}(\dot{B}_{p_{1},\infty}^{s_{1},\beta_{1}})}\leq k_{2}\|u\|_{L^{\infty}(L^{2}_{\beta_{1}})}\|u\|_{L^{2}(\dot{H}^{\alpha})},
\end{align*}
where  $\kappa=(1+1/\rho-1/2)^{-1}$, and the constant $C>0$ is independent of $u$.
\end{cor}

Now we can give a regularity criterion for the weak solution of the GNS system. For the sake of convenience, let us denote by $s_{0}=2\alpha-1-N+N/p$ and $k=\rho/2+1$.
\begin{thm}\label{thm:reg}
Assume $1/2<\alpha<(N+2)/4$ and let $\beta_{1}=2\alpha-1-N/2$. Let $u\in\mathcal{V}$ be a Leray--Hopf weak solution of the GNS system \eqref{eqn:gns}. If we suppose further $u\in L^{\infty}(L^{2}_{\beta})$ for some $\beta\leq\beta_{1}$, then $u$ turns out to be a strong solution to \eqref{eqn:gns}. More precisely, for the exponent $p$ satisfying $\mathrm{(H_{2})}$, we have $u\in C([0,\infty);\dot{B}_{p,k}^{s_{0},\beta_{1}})$, $\partial_{t}u,A_{\alpha}u\in L^{2}(\dot{B}_{p,2}^{s_{0}-\alpha,\beta_{1}})$, and there exists a vector field $\nabla\pi\in L^{2}(\dot{B}_{p,2}^{s_{0}-\alpha,\beta_{1}})$ such that
the GNS system \eqref{eqn:gns} holds in $\dot{B}_{p,2}^{s_{0}-\alpha,\beta_{1}}$ for a.e. $t>0$, together with $u(0)=u_{0}$.
\end{thm}
\begin{proof} Without loss of generality, assume that $u\in L^{\infty}(L^{2}_{\beta_{1}})$.
First, according to \cite[Lemma 2.2]{ga2000}, the weak solution $u$ is weakly continuous in $L_{\sigma}^{2}$ on $[0,\infty)$ and satisfies the following identity
\begin{align*}
&\qquad-\mu\int_{0}^{t}\int_{\mathbb{R}^{N}}\Lambda^{\alpha}u(x,t)\cdot\Lambda^{\alpha}\psi(x)dxdt+\int_{0}^{t}\int_{\mathbb{R}^{N}}((u(x,t)\otimes u(x,t)):\nabla\psi(x)dxdt\\
&=\int_{\mathbb{R}^{N}}u(x,t)\cdot\psi(x)dx-\int_{\mathbb{R}^{N}}u_{0}(x)\cdot\psi(x)dx
\end{align*}
for all $t>0$ and all $\psi\in H_{\sigma}^{\alpha_{1}}$, where $\alpha_{1}=\max\{1,\alpha\}$, $H_{\sigma}^{\alpha_{1}}$ is the closure of $C_{c,\sigma}^{\infty}(\mathbb{R}^{N})$ in the space $H^{\alpha_{1}}=L^{2}\cap \dot{H}^{\alpha_{1}}$. Consequently, for a.e. $t>0$, the generalized derivative $\partial_{t}u\in(H_{\sigma}^{\alpha_{1}})^{*}$ exists  and satisfies
\begin{equation*}
 \partial_{t}u=-A_{\alpha}u-\mathcal{P}(u\cdot\nabla u)\;\;\textrm{in}\;\;(H_{\sigma}^{\alpha_{1}})^{*}.
\end{equation*}

Based on the choice of the indices $s_{0}$ and $\beta_{1}$, the continuous embeddings
\begin{equation}\label{imb:hb}
L^{2}\hookrightarrow\dot{B}_{p,2}^{s_{0},\beta_{1}},\;\;\dot{H}^{\alpha}\hookrightarrow\dot{B}_{p,2}^{s_{0}+\alpha,\beta_{1}}\;\;\textrm{and}\;\; \dot{B}_{p_{1},2}^{s_{1},\beta_{1}}\hookrightarrow\dot{B}_{p,2}^{s_{0}-\alpha,\beta_{1}}
\end{equation}
hold. In view of Proposition \ref{prop:3.2}, both
$A_{\alpha}u$ and $\mathcal{P}(u\cdot\nabla u)$ belong to the same space $L^{2}(\dot{B}_{p,2}^{s_{0}-\alpha,\beta_{1}})$, which further implies
$\partial_{t}u\in L^{2}(\dot{B}_{p,2}^{s_{0}-\alpha,\beta_{1}})$. Combining this regularity with the fact $u_{0}\in L^{2}$, we deduce the absolute continuity of $u$ with respect to time in the sum space $\dot{B}_{p,2}^{s_{0},\beta_{1}}+\dot{B}_{p,2}^{s_{0}-\alpha,\beta_{1}}$, along with the integral representation
\begin{equation*}
  u(t)=u_{0}-\int_{0}^{t}[A_{\alpha}u+\mathcal{P}(u\cdot\nabla u)](\tau)d\tau\;\;\textrm{in}\;\;\dot{B}_{p,2}^{s_{0},\beta_{1}}+\dot{B}_{p,2}^{s_{0}-\alpha,\beta_{1}}
\end{equation*}
for all $t\geq0$.

Fix $t>0$ and consider the function $\tau\mapsto e^{-(t-\tau)A_{\alpha}}u(\tau)$ defined on $[0,t]$. Its
$\tau$-derivative exists in $L_{t}^{2}(\dot{B}_{p,2}^{s_{0}-\alpha,\beta_{1}})$, and satisfies
\begin{align*}
\partial_{\tau}e^{-(t-\tau)A_{\alpha}}u(\tau)&=A_{\alpha}e^{-(t-\tau)A_{\alpha}}u(\tau)-e^{-(t-\tau)A_{\alpha}}[A_{\alpha}u+\mathcal{P}(u\cdot\nabla u)](\tau)\\
&=-e^{-(t-\tau)A_{\alpha}}\mathcal{P}(u\cdot\nabla u)(\tau)
\end{align*}
for a.e. $\tau\in[0,t]$. Moreover, this function  is continuous with values in $\dot{B}_{p,2}^{s_{0},\beta_{1}}+\dot{B}_{p,2}^{s_{0}-\alpha,\beta_{1}}$. This feature comes from the continuity of $u$ and the strong continuity of $e^{-(t-\tau)A_{\alpha}}$ on $\dot{B}_{p,2}^{s_{0},\beta_{1}}$ and $\dot{B}_{p,2}^{s_{0}-\alpha,\beta_{1}}$. Now by integrating $\partial_{\tau}e^{-(t-\tau)A_{\alpha}}u(\tau)$ from $0$ to $t$ within the same space $\dot{B}_{p,2}^{s_{0},\beta_{1}}+\dot{B}_{p,2}^{s_{0}-\alpha,\beta_{1}}$, we arrive at the desired identity:
\begin{align*}
  u(t)&=e^{-tA_{\alpha}}u_{0}-\int_{0}^{t}e^{-(t-\tau)A_{\alpha}}\mathcal{P}(u\cdot\nabla u)(\tau)d\tau\\
  &=e^{-tA_{\alpha}}u_{0}-\Phi(\mathcal{P}(u\cdot\nabla u))(t).
\end{align*}

In the next step, we aim to prove the continuity of $w=\Phi(\mathcal{P}(u\cdot\nabla u))$ in $\dot{B}_{p,k}^{s_{0},\beta_{1}}$. For this purpose, we  estimate the time derivative of the norm $\|w(t)\|_{\dot{B}_{p,2}^{s_{0},\beta_{1}}}^{k}$ via spectral localization, namely
\begin{align*}
\frac{1}{k}\big|\frac{d}{dt}\|\dot{\Delta}_{j}w(t)\|_{L_{p}^{\beta_{1}}}^{k}\big|\leq\|\dot{\Delta}_{j}w(t)\|_{L_{p}^{\beta_{1}}}^{k-1}\|\dot{\Delta}_{j}\partial_{t}w(t)\|_{L_{p}^{\beta_{1}}}
\end{align*}
for a.e. $t>0$.
By integration over the interval $[t,t+h]$ with $t,h>0$, we have
\begin{align*}
\|\dot{\Delta}_{j}w(t+h)\|_{L_{p}^{\beta_{1}}}^{k}\leq\|\dot{\Delta}_{j}w(t)\|_{L_{p}^{\beta_{1}}}^{k}+\int_{t}^{t+h}\|\dot{\Delta}_{j}w(\tau)\|_{L_{p}^{\beta_{1}}}^{k-1}\|\dot{\Delta}_{j}\partial_{\tau}w(\tau)\|_{L_{p}^{\beta_{1}}}d\tau,
\end{align*}
and consequently
\begin{align*}
&2^{jks_{0}}\|\dot{\Delta}_{j}w(t+h)\|_{L_{p}^{\beta_{1}}}^{k}\leq2^{jks_{0}}\|\dot{\Delta}_{j}w(t)\|_{L_{p}^{\beta_{1}}}^{k}\\
&+k\int_{t}^{t+h}2^{j(k-1)(s+2\alpha)}\|\dot{\Delta}_{j}w(\tau)\|_{L_{p}^{\beta_{1}}}^{k-1}2^{j(s_{0}-\alpha)}\|\dot{\Delta}_{j}\partial_{\tau}w(\tau)\|_{L_{p}^{\beta_{1}}}d\tau.
\end{align*}
By summing over all integers $j$, we derive the following estimate:
\begin{align*}
&\|w(t+h)\|_{\dot{B}_{p,k}^{s_{0},\beta_{1}}}^{k}\leq\|w(t)\|_{\dot{B}_{p,k}^{s_{0},\beta_{1}}}^{k}\\
&+k\int_{t}^{t+h}\|w(\tau)\|_{\dot{B}_{p,\rho}^{s+2\alpha,\beta_{1}}}^{\rho/2}\|\partial_{\tau}w(\tau)\|_{\dot{B}_{p,2}^{s_{0}-\alpha,\beta_{1}}}d\tau.
\end{align*}

Upon reversing the roles of $\|w(t+h)\|_{\dot{B}_{p,2}^{s_{0},\beta_{1}}}$ and $\|w(t)\|_{\dot{B}_{p,2}^{s_{0},\beta_{1}}}$ and following the same reasoning as above, we can obtain an opposite inequality. Combining these two inequalities yields:
\begin{equation}\label{est:wth1}\begin{aligned}
&\qquad\big|\|w(t+h)\|_{\dot{B}_{p,k}^{s_{0},\beta_{1}}}^{k}-\|w(t)\|_{\dot{B}_{p,k}^{s_{0},\beta_{1}}}^{k}\big|\\
&\leq k\int_{t}^{t+h}\|w(\tau)\|_{\dot{B}_{p,\rho}^{s+2\alpha,\beta_{1}}}^{\rho/2}\|\partial_{\tau}w(\tau)\|_{\dot{B}_{p,2}^{s_{0}-\alpha,\beta_{1}}}d\tau\\
&\leq C\big(\int_{t}^{t+h}\|w(\tau)\|_{\dot{B}_{p,2}^{s+2\alpha,\beta_{1}}}^{\rho}d\tau\big)^{1/2}\big(\int_{t}^{t+h}\|\partial_{\tau}w(\tau)\|_{\dot{B}_{p,2}^{s_{0}-\alpha,\beta_{1}}}^{2}d\tau\big)^{1/2}.
\end{aligned}\end{equation}
Furthermore, by Corollary \ref{cor:lrho}, $w$ and $\partial_{t}w$ lie in $L^{\rho}(\dot{B}_{p,2}^{s+2\alpha,\beta_{1}})$ and
$L^{2}(\dot{B}_{p,2}^{s_{0}-\alpha,\beta_{1}})$ respectively. Substituting these facts into estimate \eqref{est:wth1}, we readily deduce the continuity of the norm $\|w(t)\|_{\dot{B}_{p,2}^{s_{0},\beta_{1}}}$ on $[0,\infty)$. On the other hand, since $u\in C_{w}([0,\infty),L^{2})$, it allows that $w\in C_{w}([0,\infty),\dot{B}_{p,k}^{s_{0},\beta_{1}})$. The uniform convexity of $\dot{B}_{p,k}^{s_{0},\beta_{1}}$ (see Remark \ref{rem:uc}) enables us to upgrade weak continuity to strong continuity. Consequently, $w$ is strongly continuous in $\dot{B}_{p,k}^{s_{0},\beta_{1}}$ over $[0,\infty)$.

Finally, define $\nabla\pi$ as in \eqref{def:npi}, then we have $\nabla\pi\in L^{2}(\dot{B}_{p,2}^{s_{0}-\alpha,\beta_{1}})$, and the pair $(u,\nabla\pi)$ jointly satisfies \eqref{eqn:gns} in $\dot{B}_{p,2}^{s_{0}-\alpha,\beta_{1}}$
for a.e. $t>0$. Therefore, they form a strong solution to the GNS system \eqref{eqn:gns}. This completes the proof.
\end{proof}

\begin{rem}
Our analysis builds on Propositions \ref{prop:1.2} and \ref{prop:3.2} and the embeddings \eqref{imb:hb}. By virtue of \eqref{est:con} and \eqref{cd:spb4}, we obtain $s_{1}=\alpha-1-N/2+N/p$ and $s=s_{1}-N/2-\alpha+2\alpha/\rho$, respectively. It follows from \eqref{imb:hb} that $s_{0}=N/p-N/2+\beta_{1}$ and $s_{1}-N/2=s_{0}-\alpha$. Combining these identities, we arrive at $s=N/p+2\alpha/\rho-1-N$ and, in particular, $\beta_{1}=2\alpha-1-N/2$. This shows that $\beta_{1}$ is the critical exponent for the power-type weight.
\end{rem}

\begin{rem}
Evidently, any $L^{2}$-function supported away from the origin belongs to $L_{\beta}^{2}$ for all $\beta<0$. We therefore conclude that every Leray--Hopf weak solution that vanishes uniformly for $t\geq0$ in some ball containing the origin is in fact a strong solution. This statement remains valid even for weak solutions vanishing uniformly for $t\geq0$ in a fixed ball around an arbitrary point, owing to the translation invariance of the GNS system \eqref{eqn:gns}.
\end{rem}

\bigskip
\noindent{\bf Declarations}

\bigskip
\noindent{\bf Conflict of interest.} The authors declare that there are no conflicts of interest regarding the publication of this paper.

\bigskip
\noindent{\bf Data availability.} Not applicable.

\bigskip
\noindent{\bf Authors' contributions.} Qinghua Zhang: Conceptualization, Methodology and Formal analysis, Writing--original draft preparation. Shiwei Cao: Writing--original draft preparation, Reviewing and Editing. Both authors reviewed and approved the final version of the manuscript.

\end{document}